\documentclass[11pt]{article}

\usepackage[margin=1in]{geometry}
\usepackage{amsmath}
\usepackage{amsthm}
\usepackage{newtxtext}
\usepackage[subscriptcorrection]{newtxmath}
\usepackage{booktabs}
\usepackage{graphicx}
\usepackage{url}
\usepackage{xcolor}
\usepackage[round]{natbib}
\usepackage[font=small,labelfont=bf,skip=4pt]{caption}
\usepackage[colorlinks=true,linkcolor=blue!50!black,citecolor=blue!50!black,urlcolor=blue!50!black]{hyperref}

\theoremstyle{plain}
\newtheorem{theorem}{Theorem}
\newtheorem{proposition}{Proposition}
\theoremstyle{definition}
\newtheorem{example}{Example}
\newtheorem{step}{Step}

\newcommand{\Pois}{\mathrm{Pois}}
\newcommand{\Bin}{\mathrm{Bin}}
\newcommand{\pl}{\mathrm{pl}}
\newcommand{\sbar}{\bar s}
\newcommand{\E}{E}
\newcommand{\pr}{\mathrm{pr}}
\title{Exact finite-sample inference in a discrete Neyman--Scott problem via a latent sufficient
statistic}
\author{Xiao Wang \quad and \quad Chuanhai Liu\\[4pt]
\normalsize Purdue University, West Lafayette, Indiana 47907, U.S.A.\\
\normalsize \texttt{wangxiao@purdue.edu}\quad \texttt{chuanhai@purdue.edu}}
\date{}

\begin{document}
\maketitle
\begin{abstract}
We consider exact upper confidence limits for a parameter shared by many strata, each with its own nuisance
parameters and a few Poisson counts, as in particle-physics searches whose calibration counts measure the
background rate and the detection efficiency. Existing exact limits based on a supremum over the nuisance
parameters become conservative and hard to compute as the number of strata grows. Splitting each main count into
its unobserved signal and background parts gives a complete sufficient statistic for the channel parameters. We
prove that every exactly similar test is similar conditionally on this latent statistic, and that the largest
conditional p-value over its finitely many values compatible with the data gives limits with at least nominal
coverage for every nuisance value and sample size. With one stratum and growing counts, restricting the maximum to
a confidence set for the latent statistic makes the limit first-order efficient. With many strata and a few counts
each, the maximum lengthens the first-order distance from the point estimate to the limit, relative to the limit at
the true latent value, by an explicit design factor, below 1.02 on the ten-channel Banff design. In simulations at
that design with no signal, the median 90\% limit was about 30\% shorter than the Dempster--Shafer limit and 4\%
longer than that of the optimal limit with all nuisance parameters known.
\end{abstract}


\section{Introduction}\label{sec:intro}
Is there physics beyond the Standard Model? Experiments address this question by counting candidate events
for a process that the new physics would produce, such as the decay of a new particle or the scattering of a
dark-matter particle in a detector. A clear excess of events over the background is a discovery, as for the
Higgs boson \citep{ATLAS2012,CMS2012}. In most searches no clear excess is seen, and the result is then an
upper limit on the signal rate. The limit states which theories the data exclude, and limits from different
experiments are compared and combined. A limit that undercovers can exclude a true theory, and a conservative
limit discards information from data that are costly to collect. The candidate events include background, and the
background rate and, in general, the detection efficiency are unknown and are measured by auxiliary counts.
The following two examples are used throughout the paper.

\begin{example}[On/off counting]\label{ex:onoff}
A main count $n\sim\Pois(s+b)$ and an auxiliary count $y\sim\Pois(tb)$ are independent, with $t>0$ known,
signal $s\ge0$ of interest and background $b>0$ a nuisance. Split $n=n^s+n^b$ into independent signal and
background parts, $n^s\sim\Pois(s)$ and $n^b\sim\Pois(b)$, which are not observed. For fixed $s$,
$T=n^b+y\sim\Pois\{b(1+t)\}$ is complete and sufficient for $b$ in the model for $(n^s,n^b,y)$. Given $T$,
$y\sim\Bin\{T,t/(1+t)\}$, $n^b=T-y$, and $n^s\sim\Pois(s)$ independently. The values of $T$ that can occur
with the observed $(n,y)$, which we call compatible, are $y,y+1,\dots,y+n$ when $s>0$, and $y+n$ alone when $s=0$.
\end{example}

\begin{example}[Signal with background and efficiency]\label{ex:banff}
In one search channel the number of candidate events is $n\sim\Pois(\varepsilon s+b)$, where $s$ is the signal
rate of interest, $\varepsilon$ is the unknown detection efficiency, a scale factor that converts the signal
rate into expected events and may exceed one, and $b$ is the unknown expected number of background events.
The background is measured in a control region that contains no signal, giving $y\sim\Pois(tb)$ for a known
ratio $t$ of the exposures of the two regions, and the efficiency is measured in a calibration sample, giving
$z\sim\Pois(u\varepsilon)$ for a known $u$. The three counts are independent, and $(b,\varepsilon)$ is the
nuisance parameter. Split $n=n^s+n^b$ as before, now with $n^s\sim\Pois(\varepsilon s)$. For fixed $s$,
$T=(T_s,T_b)=(n^s+z,\ n^b+y)$ has independent $\Pois\{\varepsilon(s+u)\}$ and $\Pois\{b(1+t)\}$ components,
complete and sufficient for $(\varepsilon,b)$, and given $T$, $z\sim\Bin\{T_s,u/(s+u)\}$ and
$y\sim\Bin\{T_b,t/(1+t)\}$ independently. The compatible values are $T_b=y+\nu$, $T_s=z+n-\nu$ for
$\nu=0,\dots,n$ when $s>0$, and $\nu=n$ alone when $s=0$. Experiments combine $N$ channels, for example
different decay modes or detectors, which share $s$ but have their own $b_i$, $\varepsilon_i$, $t_i$ and
$u_i$; the split and the latent statistic then apply channel by channel.
\end{example}

Example~\ref{ex:banff} with several channels was posed to the physics community as the Banff challenge on
upper limits \citep{Heinrich2008}, to compare methods on common data, and \citet{Edlefsen2009} treated it by
Dempster--Shafer analysis. Its ten-channel task has 30 counts and 21 parameters, and the counts are
small. For example, at the challenge's parameter values the expected main-channel count is below three per channel
for every signal level we study.

Statistically, this is a discrete version of the problem posed by \citet{NeymanScott1948}, in which a
parameter is shared by many strata, each of which carries its own nuisance parameters and contributes
few observations.  The classical answer, when it is available, is to condition on a sufficient statistic for
the stratum-specific parameters. Here that answer is not available, because the sufficient statistic,
$T$ in Examples~\ref{ex:onoff} and~\ref{ex:banff}, involves the unobserved split of each main count and so is not observed.  Nevertheless, we want limits that are exact in
finite samples, meaning that their coverage is at least the nominal level for every value of the nuisance
parameters and every sample size, and still efficient.

Existing exact methods take a supremum over the nuisance parameters.  The full Neyman construction
\citep{Cranmer2003,Punzi2006} and $p$-values maximized over the nuisance, possibly over a confidence set
\citep{BergerBoos1994} or over the nuisance after estimating it \citep{Lloyd2008}, are valid for every nuisance value.  With
$2N$ continuous nuisance parameters, however, the supremum is conservative and hard to compute, and the
exact construction entered in the challenge was not available for ten channels \citep{Heinrich2008}.  Profile-likelihood limits
\citep{Rolke2005} are not exact for small counts.  Higher-order likelihood methods reduce the error.
\citet{DavisonSartori2008} applied the modified likelihood root $r^*$ to this model with one and ten
channels and found coverage close to nominal, with some undercoverage when the signal is small.  Such
methods are accurate but not exact, and by Proposition~\ref{prop:z0} no method that reports finite
limits whenever every calibration count is zero can be exactly valid.  In the on/off problem of Example~\ref{ex:onoff}, the special case with known
efficiency, the recommended exact test conditions the main and auxiliary counts on their sum.  However, that test
is specific to zero signal and cannot be inverted into limits \citep{Cousins2008,Rolke2016}.  \citet{LuWu2026} construct inferential-model intervals for the on/off problem with one stratum.  Its
conditioning on $n+y$ is the case $s=0$ of the construction below: there the latent background statistic $n^b+y$ equals $n+y$ and so
is observed, whereas for $s>0$ it is not.

The incidental parameters do have a complete sufficient statistic once each main count is split into
its unobserved signal and background parts, as in Examples~\ref{ex:onoff} and~\ref{ex:banff}. We show that every exactly similar test is similar conditionally on
this latent statistic.  Exact inference, however, needs only the maximum of an exact conditional $p$-value
over the finitely many values of the latent statistic that are compatible with the data.  Sufficiency thereby replaces
the supremum over $2N$ continuous nuisance parameters with a finite maximum, which for independent
channels we bound channel by channel.  These two steps adapt Neyman structure and the maximization of
valid $p$-values to an unobserved statistic.  What makes the resulting limits useful is the choice of
statistic, the efficiency analysis and the computation.  Taking a maximum over unobservables compatible with the data is
familiar from randomization inference \citep{Rosenbaum2001,NolenHudgens2011,LiDing2016}, and
\citet{ThompsonGeyer2007} define latent and fuzzy $p$-values for latent variables with a known
conditional law.  Here the conditional law of the latent statistic depends on the nuisance parameters.
Sufficiency removes them from the conditional $p$-values, and the data restrict the latent statistic to
finitely many values.  The price is that the information in the conditional law of the latent statistic
given the data is not used.

For conditional inference, efficiency comes from the choice of
statistic.  We use a residual whose conditional mean is the same for every compatible value of the
latent statistic, so that the maximum costs little, and fixed unequal channel weights that break the
lattice of its distribution, in the spirit of the refined statistics of \citet{KabailaLloyd2006}.  We
also determine what the maximum costs, in two regimes.  With one stratum and growing counts,
restricting the maximum to an exact confidence set for the latent statistic makes the limits
first-order efficient, so that exactness costs nothing to first order, while the unrestricted maximum
inflates them by an explicit factor (Theorem~\ref{thm:cost}).  With many strata and bounded expected counts, the
regime of the Neyman--Scott problem, the unrestricted latent limit is to first order the limit obtained
from the same statistic at the true latent values, lengthened by an explicit design constant
(Theorem~\ref{thm:many}).  The constant is below $1.02$ at the challenge's design and about $1.2$ when the
backgrounds are poorly measured, and the recursion we use to compute the maximum adds a few percent more.  With no signal, the median latent limit is about $30\%$ shorter than the
Dempster--Shafer limit and within $4\%$ of the median of the optimal limit when every nuisance parameter is
known.  Limits from the modified likelihood root of
\citet{DavisonSartori2008}, with $r$ used where $r^*$ cannot be computed, covered as little as $0.84$ at the $90\%$
level there, mainly where $r$ was used.  On the challenge's single-channel design,
where we computed the limits exactly on a box, their coverage is at least $0.905$ at the $90\%$ level at
every nuisance value examined.

\section{Conditioning on a latent sufficient statistic}\label{sec:general}
\subsection{Latent conditional $p$-values and exact validity}
Let $X$ be an observed random variable with a discrete distribution $P_{\theta,\lambda}$, where $\theta$ is a
scalar parameter of interest and $\lambda\in\Lambda$ a nuisance parameter.  Suppose the model has a
complete-data representation $X=\xi(Y)$, where $Y$ is not fully observed, only its aggregate $\xi(Y)$ is, and
its distribution $P^Y_{\theta,\lambda}$ is known up to $(\theta,\lambda)$.  Complete data here means data before aggregation;
it is unrelated to the completeness in (A2).  Suppose also that a statistic $T=\tau(Y)$ with countable range satisfies,
for each fixed $\theta$,
\begin{list}{}{\setlength{\leftmargin}{2.6em}\setlength{\labelwidth}{2.1em}\setlength{\labelsep}{0.5em}\setlength{\itemindent}{0pt}\setlength{\topsep}{3pt}\setlength{\itemsep}{0pt}\setlength{\parsep}{0pt}}
\item[(A1)] the conditional distribution of $Y$ given $T=t$ does not depend on $\lambda$;
\item[(A2)] the family $\{P^T_{\theta,\lambda}:\lambda\in\Lambda\}$ of distributions of $T$ is boundedly complete.
\end{list}
Condition (A1) is all that validity requires; (A2) is used only to characterize similar tests.  We write $Q_{\theta,t}$ for the conditional distribution of $X$ given $T=t$, which by (A1) is free of
$\lambda$, and
\[
C_\theta(x)=\{t:\ Q_{\theta,t}(\{x\})>0\}
\]
for the set of values of $T$ compatible with the observation $x$. Although the statistic $T$ is not
observed, the set $C_\theta(x)$ is typically small and finite.

In Example~\ref{ex:onoff}, $\theta=s$ and $\lambda=b$, the complete data are $Y=(n^s,n^b,y)$ and the observed
data are $X=(n,y)=\xi(Y)$, with $\xi(a,b,c)=(a+b,c)$; the statistic $T=n^b+y$ satisfies (A1) and (A2), and
$C_s(n,y)=\{y,y+1,\dots,y+n\}$ for $s>0$. In Example~\ref{ex:banff}, $\lambda=(b,\varepsilon)$, the complete data
are $Y=(n^s,n^b,y,z)$, the observed data are $X=(n,y,z)=\xi(Y)$ and $T=(T_s,T_b)$, and for $s>0$ the set
$C_s(n,y,z)$ consists of the splits $(T_s,T_b)=(z+n-\nu,\ y+\nu)$, $\nu=0,\dots,n$. With several channels
these vectors, maps and latent statistics apply channel by channel.

For each $t$ let $S_{\theta,t}$ be a real function of $x$, allowed to depend on $t$, and let
\[
p_{\theta,t}(x)=Q_{\theta,t}\{S_{\theta,t}(X')\ge S_{\theta,t}(x)\}
\]
be the exact conditional $p$-value of the observed value of $S_{\theta,t}$ when $T=t$, where $X'$ is a
random variable with distribution $Q_{\theta,t}$.  We define the plausibility of $\theta$, in the terminology of
inferential models \citep{Martin2015,MartinLiu2015}, as
\begin{equation}\label{eq:pl}
\pl_x(\theta)=\sup_{t\in C_\theta(x)}p_{\theta,t}(x).
\end{equation}
The maximum in \eqref{eq:pl} includes values of $T$ that the data make implausible; they can be screened out
by an exact confidence set for $T$, at the price of adding its error probability $\gamma$ \citep{BergerBoos1994}.  This
restricted version uses $\gamma\in(0,1)$, useful when $\gamma<\alpha$, and a set $R_\gamma(x)$ of values of $T$ with
$\pr_{\theta,\lambda}\{T\in R_\gamma(X)\}\ge1-\gamma$ for every $\theta$ and $\lambda$, the supremum over an empty set being $0$:
\begin{equation}\label{eq:plg}
\pl^\gamma_x(\theta)=\min\Bigl\{1,\ \gamma+\sup_{t\in C_\theta(x)\cap R_\gamma(x)}p_{\theta,t}(x)\Bigr\}.
\end{equation}
In both examples such a set comes from the background layer, whose law given $T$ has no parameter.
Given $T_b=\tau$, $y\sim\Bin\{\tau,t/(1+t)\}$, so
\begin{equation}\label{eq:Rg}
R_\gamma(x)=\bigl\{\tau:\ \pr(Y\le y)>\gamma/2,\ \pr(Y\ge y)>\gamma/2\bigr\},
\end{equation}
where $Y\sim\Bin\{\tau,t/(1+t)\}$, contains $T_b$ with conditional probability at least $1-\gamma$ given every value of $T$.  With several
channels, $\gamma$ is divided between them.

The maximum in \eqref{eq:pl} plays the role that the supremum over $\lambda$ plays in the usual exact
construction, $\sup_\lambda\pr_{\theta,\lambda}\{S(X')\ge S(x)\}$ for a statistic $S$ free of $t$ \citep{BergerBoos1994}.  That supremum
is over a continuous set whose dimension grows with the number of strata, and since
$P_{\theta,\lambda}=\int Q_{\theta,t}\,dP^T_{\theta,\lambda}(t)$ it is at most the maximum of $Q_{\theta,t}\{S(X')\ge S(x)\}$ over all $t$ in the support of
$T$, whereas \eqref{eq:pl} is over the finite set $C_\theta(x)$ determined by the data, with a statistic that may depend
on $t$.

We first characterize the exactly similar tests.
\begin{theorem}\label{thm:neyman}
Under (A1) and (A2), a test $\phi(X)$, possibly randomized, has size exactly $\alpha$ under
$P_{\theta,\lambda}$ for every $\lambda\in\Lambda$ if and only if $\E_{Q_{\theta,t}}\phi=\alpha$ for every $t$ outside a set that is
null under $P^T_{\theta,\lambda}$ for every $\lambda\in\Lambda$.
\end{theorem}
This is Neyman structure \citep[Ch.~4]{LehmannRomano2022} with a statistic that is not observed.  When
$T$ is observed, as in the comparison of two Poisson means, it leads to the usual conditional tests.
Here it implies that an exactly similar test must be similar conditionally on a quantity that is not
observed.  Exact validity, as opposed to similarity, needs less.
\begin{theorem}\label{thm:valid}
Under (A1), for every $\theta$, $\lambda$, $\alpha\in(0,1)$ and every sample size,
$\pr_{\theta,\lambda}\{\pl_X(\theta)\le\alpha\}\le\alpha$ and $\pr_{\theta,\lambda}\{\pl^\gamma_X(\theta)\le\alpha\}\le\alpha$.  The same holds
for any upper bound on $\pl_x(\theta)$ or $\pl^\gamma_x(\theta)$.  Consequently $\{\theta:\pl_X(\theta)>\alpha\}$ and
$\{\theta:\pl^\gamma_X(\theta)>\alpha\}$ are $1-\alpha$ confidence sets for every $\lambda$.
\end{theorem}
The proof uses only that the realized latent value is compatible with the data, so that
$\pl_X(\theta)\ge p_{\theta,T}(X)$, and that $p_{\theta,T}(X)$ is super-uniform given $T$.  Completeness is not needed for validity.  It is needed only to show that conditioning on $T$ is
unavoidable for similarity.  By Theorem~\ref{thm:valid}, $\pl_x$ is a valid plausibility contour for $\theta$, and the confidence set is
its $\alpha$-cut.

In Examples~\ref{ex:onoff} and~\ref{ex:banff} the set $C_\theta(x)$ shrinks at the boundary $\theta=0$, where the latent signal count vanishes. We use
there the set of values compatible at $\theta>0$, which contains $C_0(x)$; by Theorem~\ref{thm:valid} the
resulting upper bound on \eqref{eq:pl} is still valid.

\subsection{Residual statistics}\label{sec:resid}
Theorem~\ref{thm:valid} permits any ordering statistic $S_{\theta,t}$, that is, any function of the data, possibly
depending on $t$, whose large values count as evidence against $\theta$, so its choice concerns efficiency.  At the true
value of $T$ the conditional $p$-value is super-uniform, and the cost of the maximum is the variation of
$t\mapsto p_{\theta,t}(x)$ over the compatible set.  We therefore seek a statistic whose observed value and
conditional centre do not change with the compatible latent value.  This connects with the construction
of estimating functions that are insensitive to nuisance parameters through conditioning
\citep{Godambe1976,Hanfelt2003}.  Here we also want the conditional tail probabilities to be stable over the
compatible values.  A statistic $S_\theta$ that does not depend on $t$ is conditionally centred if
\begin{equation}\label{eq:centred}
\E_{Q_{\theta,t}}\{S_\theta(X)\}=m_\theta\{A(x)\}\qquad \mbox{for all}\ t\in C_\theta(x),
\end{equation}
where $A(X)$ is fixed under every $Q_{\theta,t}$ with $t\in C_\theta(x)$.  The centre is then the same for every
compatible value, although the spread, shape and discreteness of the conditional law can still change
with $t$.  We use \eqref{eq:centred} as a design principle and assess the cost of the maximum separately.
In both examples a linear residual has this property.

\begin{proposition}\label{prop:onoff-centred}
In Example~\ref{ex:onoff}, the residual $R=n-y/t$ satisfies $\E(R\mid T=\tau)=s$ and
$\operatorname{var}(R\mid T=\tau)=s+\tau/t$ for every $\tau$.
\end{proposition}
Small $R$ is evidence against large $s$.  For the compatible values $\tau=y+\nu$ we therefore take
\[
p_{s,\tau}(n,y)=\pr\Bigl(n^s+\tau-y'\,\frac{1+t}{t}\le n-\frac yt\Bigr),\qquad n^s\sim\Pois(s),\ \ y'\sim\Bin\Bigl(\tau,\frac t{1+t}\Bigr).
\]
The observed value $n-y/t$ does not involve $s$, and $n^s$ is stochastically increasing in $s$.  Hence each
$p_{s,\tau}$, and so $\pl_{n,y}(s)$, is non-increasing in $s$.  Thus the plausibility region is an interval
$[0,\sbar)$, possibly empty, and bisection locates $\sbar$ to any required tolerance.

\begin{figure}[t]
\centering\includegraphics[width=\textwidth]{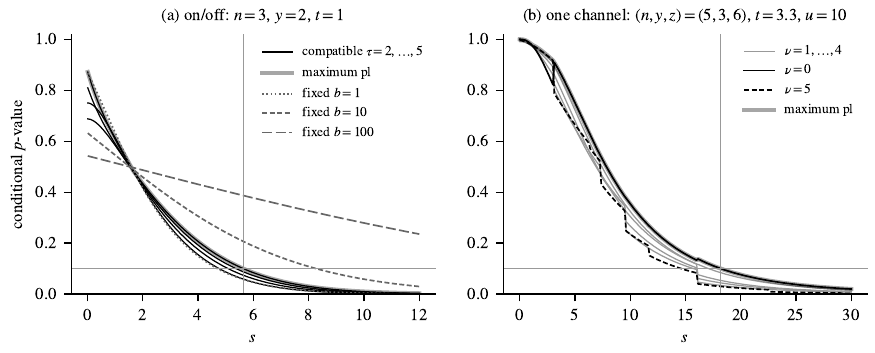}
\caption{Conditional $p$-values at the compatible values of the latent statistic (thin lines) and their
maximum, the plausibility $\pl_x(s)$ (thick grey line); the horizontal line is $\alpha=0.1$ and the vertical
line the $90\%$ upper limit.  (a) On/off counting with $t=1$, $n=3$, $y=2$; the broken lines are
$\pr_{s,b}(R\le1)$ at fixed $b$, whose supremum over $b$ defines the usual exact construction with the same
statistic.  (b) One channel of Example~\ref{ex:banff} with $t=3.3$, $u=10$ and $(n,y,z)=(5,3,6)$.}
\label{fig:contour}
\end{figure}
Figure~\ref{fig:contour}(a) shows a small case, $t=1$, $n=3$ and $y=2$, for which the residual is $R=1$
and the compatible values are $\tau=2,\dots,5$.  At $s=4$ the four conditional $p$-values are $0.154$, $0.175$,
$0.192$ and $0.206$, and the $90\%$ upper limit is $5.63$.  For $s>1.62$, and so near the limit, the largest
value $\tau=y+n$ attains the maximum here, as the conditional variance $s+\tau/t$, which increases with $\tau$,
suggests.  The
usual exact construction, which takes the supremum over $b$ of the unconditional probability $\pr_{s,b}(R\le r)$
for the same residual, fails here.  As $b\to\infty$, $R$ is asymptotically normal
with mean $s$ and variance $s+b(1+t)/t\to\infty$, so $\pr_{s,b}(R\le1)\to1/2$, and $\sup_b\pr_{s,b}(R\le1)\ge1/2$ for
every $s$.  The resulting limit is infinite at every level $\alpha<1/2$.  The supremum is approached at
backgrounds that the data rule out, since given $(n,y)$ the latent statistic is at most $y+n=5$.

In Example~\ref{ex:banff} with $N$ channels, given the latent statistic the calibration counts can be reduced to
their sum $\sum_iz_i$, which is sufficient for $s$.  Its upper-tail probability, however, is largest over the
compatible values when every main count is assigned to the signal, $T_{s,i}=z_i+n_i$, because the binomial law
of $z_i$ is stochastically increasing in $T_{s,i}$; the background counts $y_i$ would then not be used.  We therefore
seek an additive statistic that uses them and has the same conditional centre for every compatible split.
Write $a_i(s)=u_i/(s+u_i)$, $q_i=t_i/(1+t_i)$ and $M_i=n_i+y_i+z_i=T_{s,i}+T_{b,i}$.  A term $z_i+c_iy_i$ has conditional
mean $a_i(s)M_i+\{c_iq_i-a_i(s)\}T_{b,i}$, which depends only on $M_i$ exactly when $c_i=a_i(s)/q_i$.  With fixed weights
$w_i>0$ this gives
\begin{equation}\label{eq:score}
S=\sum_{i=1}^Nw_i\{z_i+c_i(s)\,y_i\},\qquad c_i(s)=\frac{u_i(1+t_i)}{(s+u_i)\,t_i}.
\end{equation}
Each term is $z_i+c_i(s)y_i=a_i(s)\{M_i-r_i(s)\}$, where $r_i(s)=n_i-y_i/t_i-sz_i/u_i$ is the residual of channel $i$, its
main count minus its estimated background and signal.  Up to a factor, $r_i(s)$ is also the only linear statistic
$An_i+By_i+Cz_i$ whose mean $b_i(A+Bt_i)+\varepsilon_i(As+Cu_i)$ vanishes for every $b_i$ and $\varepsilon_i$.  The weights determine
how the channels are combined and are discussed below.
\begin{proposition}\label{prop:resid}
For every compatible $(T_{s,i},T_{b,i})$,
\[
\E\{z_i+c_i(s)y_i\mid T_{s,i},T_{b,i}\}=\frac{u_iM_i}{s+u_i},\qquad
\operatorname{var}\{z_i+c_i(s)y_i\mid T_{s,i},T_{b,i}\}=\Bigl(\frac{u_i}{s+u_i}\Bigr)^2\Bigl(\frac{sT_{s,i}}{u_i}+\frac{T_{b,i}}{t_i}\Bigr).
\]
\end{proposition}
So \eqref{eq:centred} holds with $A(x)=(M_1,\dots,M_N)$ and $m_s=\sum_iw_iu_iM_i/(s+u_i)$, because $T_{s,i}+T_{b,i}=M_i$.  With
equal weights the statistic is $S_0=\sum_i\{z_i+c_i(s)y_i\}$, whose conditional law has many ties, and its atoms make
the $p$-value conservative even at the true latent value.  Fixed unequal weights $w_i=1+\eta\phi_i$, with
$\phi_i\in[-1,1]$ chosen in advance, give $S_0+\eta H$ with $H=\sum_i\phi_i\{z_i+c_i(s)y_i\}$.  For small $\eta$ this orders outcomes
with equal $S_0$ by $H$, and for larger $\eta$ it can also reorder outcomes with different $S_0$.  The weights
therefore define a different fixed ordering, which keeps Theorem~\ref{thm:valid}; they are motivated by reducing
discreteness, and their effect on length is assessed numerically.  Only the lexicographic order by $(S_0,H)$
would refine the ties of $S_0$ alone, so that no conditional $p$-value of $S_0$ could increase, but the recursion
of \S\ref{sec:computation} would need a finer discretization than we used.  We use $\eta=0.2$, chosen from the spreads $0$ to
$0.5$ compared in Appendix~\ref{S:choice} at the design and challenge truth of Table~\ref{tab:ten}; the
heterogeneous truth, the nuisance scans and the challenge files were not used in this choice.

Figure~\ref{fig:contour}(b) shows one channel with $t=3.3$, $u=10$ and $(n,y,z)=(5,3,6)$.  By
Proposition~\ref{prop:resid} the conditional variance is linear in the split, with slope proportional to
$1/t-s/u$.  For $s>u/t=3.03$ it is largest at $\nu=0$, which assigns every main count to the signal, and
in this example that split attains the maximum for every $s>3.03$.  At the $90\%$ limit, $18.18$, the six conditional
$p$-values range from $0.03$ to $0.10$.  The maximum need not be monotone in $s$.  Each conditional
$p$-value jumps where the threshold for $z$ in its tail event changes by one, and here the maximum
increases by up to $0.007$ at three such points.  The interval-checked limits of \S\ref{sec:cert} allow for
this.

\section{Theory}\label{sec:theory}
\subsection{What the maximum costs}
Theorem~\ref{thm:valid} holds for every sample size, so the remaining question is efficiency. We
answer it as the counts grow, in Example~\ref{ex:onoff}. Let $z_\alpha=\Phi^{-1}(1-\alpha)$.
\begin{theorem}\label{thm:cost}
Fix $t>0$, $s_0>0$, $b_0>0$ and $\alpha\in(0,1/2)$, and in Example~\ref{ex:onoff} let $s=ks_0$ and $b=kb_0$,
$k=1,2,\ldots$.  Let
$\sigma^2=s_0+b_0(1+t)/t$, so that $k\sigma^2$ is the variance of $R=n-y/t$ and the inverse of the efficient
information for $s$.  Let $\sbar_k$ and $\sbar^\gamma_k$ be the upper limits at level $\alpha$ from \eqref{eq:pl} and
from \eqref{eq:plg} with the residual $R$, the set \eqref{eq:Rg} and $\gamma=\gamma_k$, where $\gamma_k\to0$ and
$k^{-1}\log(1/\gamma_k)\to0$.  Then, in probability as $k\to\infty$,
\[
\frac{\sbar_k-R}{z_\alpha\sigma k^{1/2}}\to\kappa=\Bigl\{1+\frac{s_0}{ts_0+(1+t)b_0}\Bigr\}^{1/2},\qquad
\frac{\sbar^\gamma_k-R}{z_\alpha\sigma k^{1/2}}\to1.
\]
\end{theorem}
The profile-likelihood upper limit has the second property. So the restricted latent limit is exact
for every $k$ and first-order efficient, and the unrestricted one is exact and inflated by $\kappa$. The
mechanism is visible in Proposition~\ref{prop:onoff-centred}. The conditional variance $s+\tau/t$
increases with $\tau$; near the limit the unrestricted maximum is attained, to first order, at the largest
compatible value $\tau=y+n$, which exceeds the true $T$ by the signal count $n^s$, and the resulting excess variance $n^s/t$ is of the same
order as the variance itself. It is largest when the background is poorly measured. With $s_0=b_0$,
$\kappa=1.155$ at $t=1$ and $\kappa=1.069$ at $t=3$. The restriction keeps only values of $T$ within
$O\{(k\log(1/\gamma_k))^{1/2}\}$ of the truth, where the variance changes by a negligible fraction.

Theorem~\ref{thm:cost} concerns one stratum whose counts grow. The Neyman--Scott regime has many
strata, each with a few counts, and there the maximum behaves differently.
\begin{theorem}\label{thm:many}
Fix $s_0>0$ and $\alpha\in(0,1/2)$.  In Example~\ref{ex:banff} with $N$ channels and the statistic
\eqref{eq:score}, let $N\to\infty$ with $(t_i,u_i,b_i,\varepsilon_i,w_i)$ in a fixed compact subset of $(0,\infty)^5$ for
every $i$.  Write $a_i=u_i/(s_0+u_i)$, $r_i(s)=n_i-y_i/t_i-sz_i/u_i$,
\[
v_i=\varepsilon_is_0\,\frac{s_0+u_i}{u_i}+b_i\,\frac{1+t_i}{t_i},\qquad
g_i=\Bigl|\frac1{t_i}-\frac{s_0}{u_i}\Bigr|\times\begin{cases}\varepsilon_is_0,&1/t_i>s_0/u_i,\\ b_i,&\text{otherwise},\end{cases}
\]
\[
\tau_N^2=\frac{\sum_iw_i^2a_i^2v_i}{\bigl(\sum_iw_ia_i\varepsilon_i\bigr)^2},\qquad
\kappa_N^2=1+\frac{\sum_iw_i^2a_i^2g_i}{\sum_iw_i^2a_i^2v_i}.
\]
Let $\hat s_N$ be the root of $D_N(s)=\sum_iw_iu_ir_i(s)/(s+u_i)=0$ in $[s_0-\delta,s_0+\delta]$, which for a small
enough fixed $\delta>0$ exists and is unique with probability tending to one.  Let $\sbar_N$ be the upper limit at level $\alpha$ from \eqref{eq:pl}, and
$\sbar^{\,o}_N$ the limit from the conditional $p$-value at the true value of the latent statistic.  Then,
in probability as $N\to\infty$,
\[
\frac{\sbar_N-\hat s_N}{z_\alpha\tau_N\kappa_N}\to1,\qquad\frac{\sbar^{\,o}_N-\hat s_N}{z_\alpha\tau_N}\to1.
\]
\end{theorem}
The proof (Appendix~\ref{S:proofs}) approximates every conditional $p$-value by a normal tail, uniformly over
the data-dependent compatible splits, and uses the linearity of the conditional variance in each split to locate
the maximum. It excludes values of $s$ far above the estimate by a separate tail bound, which handles a
contour that need not be monotone. The variance of $D_N(s_0)$ is $\sum_iw_i^2a_i^2v_i$, so $\tau_N$ is the asymptotic standard deviation of the
estimator $\hat s_N$ defined by the weighted residuals, and the benchmark $\sbar^{\,o}_N$, which needs the
unobserved latent statistic, is to first order the Wald limit $\hat s_N+z_\alpha\tau_N$. The maximum over
compatible values costs the factor $\kappa_N$. By Proposition~\ref{prop:resid} the conditional variance of
channel $i$'s term is linear in its split, with slope proportional to $1/t_i-s/u_i$, so to first order the maximum moves
each channel to the extreme split with the larger variance, and $g_i$ is the expected excess. In the
on/off limit, $u_i\to\infty$ and $\varepsilon_i=1$, $\kappa_N$ reduces to the $\kappa$ of Theorem~\ref{thm:cost}. The factor is
close to one when every channel's background and efficiency are calibrated by large auxiliary counts. At
the challenge's ten-channel design it lies between $1.0005$ and $1.013$ for $1\le s_0\le25$, and with $t_i=1$
and $u_i=100$ it reaches $1.2$ (\S\ref{sec:sim-banff}). Theorem~\ref{thm:many} concerns the maximum itself. The
recursion of \S\ref{sec:computation} bounds it from above, and in the simulations of \S\ref{sec:sim-banff} it
added a further $2$ to $11\%$ to $\sbar_N-\hat s_N$. Restricting each channel's maximum does not remove
the factor $\kappa_N$, because with $\gamma$ divided among $N$ channels the sets \eqref{eq:Rg} eventually contain every compatible
value. Among estimators defined by weighted residuals, $\hat s_N$ is efficient when $w_ia_i$ is proportional
to $\varepsilon_i/v_i$, which depends on the nuisance parameters. The scores for $s$, $b_i$ and $\varepsilon_i$ in
channel $i$ are linear in its counts, and $r_i(s_0)$ spans the mean-zero linear functions uncorrelated with the
two nuisance scores, so it is proportional to the efficient score for $s$, with efficient information $\varepsilon_i^2/v_i$. With $w_ia_i$ proportional to $\varepsilon_i/v_i$, $\hat s_N$ therefore attains the information bound $(\sum_i\varepsilon_i^2/v_i)^{-1}$, and the benchmark $\sbar^{\,o}_N$ is then the efficient
limit to first order. At the challenge truth equal weights are nearly optimal, and the tie-breaking weights $w_i=1+0.2\phi_i$ of \S\ref{sec:resid} have asymptotic efficiency
$0.988$. At the heterogeneous truth of \S\ref{sec:sim-banff}, where the efficiencies differ tenfold
between channels, their efficiency is $0.71$ at $s_0=1$ and $0.98$ at $s_0=25$. The incidental-parameter effect that gives the
Neyman--Scott problem its name is present here and depends on the design. Consider identical channels at
$s_0=5$, $b=0.3$ and $\varepsilon=0.1$. Under standard M-estimation conditions, the probability limits of the profile maximum likelihood estimator as
$N\to\infty$ are the maximizers of the expected per-channel profile log-likelihood. Computed numerically, these maximizers are $4.98$ and $5.00$ at $(t,u)=(15,50)$ and $(33,95)$ and $5.05$ at $(3.3,10)$, but $3.41$ at $(1,10)$ and $0$ at
$(1,100)$ (Appendix~\ref{S:profile}). In contrast, $\hat s_N$ is
consistent and the latent limits are exact for every $N$.

\subsection{Infinite limits when no efficiency event is seen}\label{sec:z0}
The calibration counts $z_i$ are the only direct information about the efficiencies. When all of them are zero,
the data cannot exclude efficiencies near zero, and with a small efficiency the main counts say little about $s$.
The following proposition shows that any upper limit that is valid over the full nuisance space must then be
infinite with probability at least $1-\alpha$.
\begin{proposition}\label{prop:z0}
In Example~\ref{ex:banff} with $N$ channels and nuisance space $(0,\infty)^{2N}$, let $\sbar$ be any upper limit with
$\pr\{s\le\sbar(X)\}\ge1-\alpha$ for all $s$ and all nuisance values.  Then for every $c\ge0$, $\kappa_i>0$ and $b_i>0$,
$\pr_{n_i\sim\Pois(c\kappa_i+b_i),\,y_i\sim\Pois(t_ib_i)}\{\sbar(n,y,0)=\infty\}\ge1-\alpha$, where $\sbar(n,y,0)$ is the limit
at data with $z_1=\dots=z_N=0$.
\end{proposition}
This is an instance of the impossibility results of \citet{GleserHwang1987} and \citet{Dufour1997}.  As
$\varepsilon_i\to0$ with $\varepsilon_is$ fixed, distributions with arbitrarily large $s$ converge to one law, under which
all $z_i$ vanish.  The argument needs efficiencies arbitrarily close to zero, and it fails if they are
known to exceed a positive bound.  Over the full nuisance space, a method that reports finite limits
whenever all $z_i$ are zero, as a Bayesian analysis with a proper prior on $s$ does, cannot be exactly
valid.  Profile likelihood need not give finite limits there: with one channel and $n=z=0$ the profile
likelihood does not depend on $s$, so its regions are unbounded.  The latent limits are consistent with Proposition~\ref{prop:z0}.  With one
channel and $z=0$, the signal layer becomes uninformative as $s\to\infty$.  Under every candidate, $z'\to0$ in
probability, so each conditional $p$-value tends to $\pr\{\Bin(y+\nu,t/(1+t))\ge y\}$, and $\pl_x(s)$ tends to
$\pr\{\Bin(y+n,t/(1+t))\ge y\}$.  This is the $p$-value of the conditional binomial test, given $n+y$, of a
deficit of main counts, so the latent limit is infinite unless that test rejects at level $\alpha$.  Under
every law in Proposition~\ref{prop:z0}, $y$ given $n+y$ is binomial with success probability at most
$t/(1+t)$, so the test rejects with probability at most $\alpha$.  With several channels and all $z_i=0$,
the interval-checked limits of \S\ref{sec:cert} are infinite, because the interval bound on $[a,\infty)$ then
equals one.

\subsection{Empty regions and normalization}\label{sec:empty}
Theorems~\ref{thm:cost} and~\ref{thm:many} assume a positive signal. At the boundary $s=0$, a procedure that is
close to similar excludes $s=0$ in about a fraction $\alpha$ of background-only experiments, and with the
present statistic this usually happens because no $s\ge0$ is plausible at level $\alpha$. Let
$m_x=\sup_{s\ge0}\pl_x(s)$. The region $\{s:\pl_x(s)>\alpha\}$ is empty exactly when $m_x\le\alpha$, and since
$\{m_X\le\alpha\}\subseteq\{\pl_X(s)\le\alpha\}$ this has probability at most $\alpha$ for every $s$ and $\lambda$. The contour $\pl_x$ is that
of a projected random set, and $1-m_x$ is the probability that its image conflicts with the constraint $s\ge0$
(Appendix~\ref{S:im}). A normalized assessment has maximum one. The straightforward normalization
divides by $m_x$, which conditions the random set on a nonempty image, and gives nonempty regions at every
level. The elastic belief method of \citet{ErminiLeafLiu2012} instead enlarges a conflicting prediction only
until it meets the constraint; see also \citet[\S4.2]{MartinLiu2014} and \citet{LuWu2026}. For a contour this completion changes only
empty regions.
\begin{proposition}\label{prop:complete}
Suppose that $M_x=\{s\ge0:\pl_x(s)=m_x\}$ is nonempty, and let $\pl^E_x(s)=1$ for $s\in M_x$ and
$\pl^E_x(s)=\pl_x(s)$ otherwise.  Then $\sup_s\pl^E_x(s)=1$, $\pl_x\le\pl^E_x\le\pl_x/m_x$, $\pr_{s,\lambda}\{\pl^E_X(s)\le\alpha\}\le\alpha$ for every
$s$, $\lambda$ and $\alpha\in(0,1)$, and $\{s:\pl^E_x(s)>\alpha\}$ equals $\{s:\pl_x(s)>\alpha\}$ if $m_x>\alpha$ and $M_x$ otherwise.
\end{proposition}
Both normalized contours dominate $\pl_x$ and so are valid, and the completed regions are contained in the
rescaled ones. Rescaling also enlarges nonempty regions. Our contours are mostly decreasing in $s$, so $m_x$
is usually $\pl_x(0)$; for a single count with known background the rescaled contour is the $\mathrm{CL}_s$ ratio
\citep{Read2002}. On the first 300 data sets of Table~\ref{tab:ten} at the challenge truth, with $m_x$ and its maximizers computed
from the recursion bound of \S\ref{sec:computation}, $m_x$ was below one in every
data set, with median $0.55$ at $s=0$ and $0.75$ at $s=1$. On these data sets, rescaling raised the median $90\%$ limit from $3.11$ to $4.05$
at $s=0$ and from $4.57$ to $5.10$ at $s=1$. Elastic completion left every nonempty region unchanged, and 22 of the 24 empty regions at $s=0$ became
$\{0\}$. Normalizing a computed upper bound need not reproduce the normalization of the exact contour, so
these figures describe the computed contours. As confidence limits we report those of the raw contour,
$[0,\sbar]$ with $\sbar=0$ for an empty region; the normalized contours are the corresponding normalized
assessments. The reported limits agree with the elastic upper limits, up to the step $0.05$ of the search, except when an empty region has a
maximizer above zero, which happened in 3 of these 600 data sets with $s\le1$, with maximizers below $0.1$.

Suppose that every $n_i$ is zero.  The latent split is then unique, $T_{s,i}=z_i$ and $T_{b,i}=y_i$, and every term of
\eqref{eq:score} is largest at the observed counts, so
\[
\pl_x(s)=\prod_i\Bigl(\frac{u_i}{s+u_i}\Bigr)^{z_i}\Bigl(\frac{t_i}{1+t_i}\Bigr)^{y_i}.
\]
If some $z_i>0$ this decreases from $m_x=\prod_i\{t_i/(1+t_i)\}^{y_i}$, and $M_x=\{0\}$.  With one channel,
$(n,y,z)=(0,4,10)$, $t=1$ and $u=10$, we have $m_x=1/16$ and an empty $90\%$ region.  Rescaling gives $[0,2.59)$,
whereas the completion gives $\{0\}$, and for $s>0$ the completed plausibility is one sixteenth of the rescaled
one.  If every $z_i$ is also zero, $\pl_x$ does not depend on $s$ and both normalized regions are $[0,\infty)$, in line
with Proposition~\ref{prop:z0}.

\section{Computation}\label{sec:computation}
\subsection{A recursion for the maximum}
Suppose $X=(X_1,\dots,X_N)$ consists of independent units, $T=(T_1,\dots,T_N)$ with $T_i$ attached to unit
$i$, $Q_{\theta,t}=\bigotimes_iQ^{(i)}_{\theta,t_i}$, $C_\theta(x)=\prod_iC^{(i)}_\theta(x_i)$, and
$S_{\theta,t}(x)=\sum_iS^{(i)}_{\theta,t_i}(x_i)$.  Put $E_i=S^{(i)}_{\theta,t_i}(x_i)-S^{(i)}_{\theta,t_i}(X_i')$ with
$X_i'\sim Q^{(i)}_{\theta,t_i}$, $g_{N+1}(c)=\mathbf 1\{c\le0\}$, and
\begin{equation}\label{eq:recursion}
g_k(c)=\max_{t_k\in C^{(k)}_\theta(x_k)}\E\{g_{k+1}(c+E_k)\}\qquad(k=N,\dots,1).
\end{equation}
\begin{proposition}\label{prop:recursion}
$g_1(0)\ge\pl_x(\theta)$, so $g_1(0)$ is a valid plausibility by Theorem~\ref{thm:valid}.  Each $g_k$ is
non-increasing, and computing \eqref{eq:recursion} on a grid $c_j=j\delta$ with every atom of $E_k$
rounded down to a multiple of $\delta$, the value $1$ below the grid and the edge value above it, gives
an upper bound on $g_1(0)$.
\end{proposition}
Here $x$ and the candidate sets are fixed, and $E_1,E_2,\dots$ are generated as reference outcomes.  The state $c$ is the
accumulated difference from the units already generated, $g_{N+1}$ records whether the tail event has
occurred, and $g_k(c)$ is the largest probability of reaching it from state $c$ when the candidates of later units
may respond to earlier reference outcomes.  With one unit, $g_1(0)=\max_{t_1}\pr(E_1\le0)=\pl_x(\theta)$ exactly.  With two,
$g_1(0)=\max_{t_1}\E\{\max_{t_2}F_{t_2}(-E_1)\}$, where $F_{t_2}(v)=\pr_{t_2}(E_2\le v)$, whereas $\pl_x(\theta)=\max_{t_1}\max_{t_2}\E\{F_{t_2}(-E_1)\}$;
moving the inner maximum inside the expectation is the source of the excess, and grid rounding is a separate
approximation.  The recursion thus replaces a maximum over $\prod_i|C^{(i)}_\theta(x_i)|$ candidate vectors by $N$
maxima over the units' own candidates.  Although the functions $g_k$ are computed backward, the candidate for
unit $k$ may depend on the accumulated difference $\sum_{i<k}E_i$ of earlier units in the forward reference
experiment, whereas the exact maximum keeps each candidate vector fixed across all reference outcomes.  The
bound therefore depends on the order of the units, here their index order, although the maximum does not,
and the smallest of the bounds from several orders is again an upper bound; Appendix~\ref{S:num}
gives a two-unit example.  Each step is a convolution, computed by the fast Fourier transform.  The grid spans
the sum over units of the largest $|E_k|$, so with $G$ points its spacing $\delta$ grows like $N/G$ while the
spread of the statistic grows like $N^{1/2}$.  Rounding moves the sum by less than $N\delta$, of order $N^2/G$, so
$G/N^{3/2}\to\infty$ suffices for this error to be negligible relative to the spread.  At the challenge constants with $s=5$, refining the
grid sixteenfold lowered the $90\%$ limits by a median paired decrease of $0.05$ with $N=10$ and $2^{15}$ points
and $0.09$ with $N=50$ and $2^{16}$ points, about $1\%$ and $4\%$ of their distance from the true $s$.  We use $2^{14}$ points for the ten-channel computations other than Table~\ref{tab:many}, and
$2^{15}$ and $2^{16}$ points for ten and fifty channels in Table~\ref{tab:many}.  A restricted
maximum uses the same recursion with each unit's candidates intersected with its share of
$R_\gamma(x)$.

\subsection{Interval-checked upper limits}\label{sec:cert}
For an upper limit, $\sbar_\alpha(x)=\sup\{\theta:\pl_x(\theta)>\alpha\}$, with $\sup\emptyset=0$.  This is the limit of the raw contour
\eqref{eq:pl} that we report; the rescaled limit of \S\ref{sec:empty} would instead invert $\pl_x$ at level $\alpha m_x$.  If $\pl_x$ is non-increasing, as in
Example~\ref{ex:onoff}, bisection locates $\sbar_\alpha$ to any required tolerance.  Otherwise the set $\{\theta:\pl_x(\theta)>\alpha\}$ need not
be an interval, and $\sbar_\alpha$ requires an upper bound on $\pl_x$ over intervals of $\theta$.  For
\eqref{eq:score} such a bound is available.
\begin{proposition}[Interval bound]\label{prop:cert}
Fix $0\le s_a<s_b\le\infty$ and compute \eqref{eq:recursion} for \eqref{eq:score} with the binomial laws at
$s_a$ and every atom replaced by $E_i^-=w_i[(z_i-z_i')+\min\{c_i(s_a)(y_i-y_i'),\,c_i(s_b)(y_i-y_i')\}]$, with
$c_i(\infty)=0$.  The result is at least $g_1(0)$ evaluated at every $s\in[s_a,s_b]$.
\end{proposition}
Three limits should be distinguished: $\sbar_\alpha$, defined by the exact maximum; the limit defined by the
recursion on its grid, which is at least $\sbar_\alpha$ in exact arithmetic because $g_1(0)\ge\pl_x$; and the
limit computed in floating-point arithmetic.  We call the computed limits interval-checked: in exact arithmetic, the search below bounds $g_1(0)$, and
hence $\pl_x(s)$, by $\alpha$ for every $s$ above them.  Appendix~\ref{S:num}
states the algorithm and its invariant.  The
convolutions are computed in double precision by the fast Fourier transform, with $10^{-12}$ added at each
step and the result clipped to $[0,1]$.  We have not proved a bound on the floating-point error, so the
method is an analytically conservative algorithm whose numerical accuracy is checked empirically.  On the first
20 data sets of task~2 at three values of $s$, the computed values exceeded the same recursion evaluated by
direct convolution in quadruple precision by $5\times10^{-12}$ to $10^{-11}$, the accumulated guard (Appendix~\ref{S:num}).  Starting from the bisection limit, we check intervals $[a,a+h]$ upward, doubling $h$ after a
success and halving it after a failure, until a final interval $[\cdot,\infty)$ closes the search.  In
detail, bisection on $[0,5000]$ gives the starting value $a_0$.  The bracket is widened to $[5000,10^6]$ when
$\pl_x(5000)>\alpha$, and the limit is reported infinite when $\pl_x(10^6)>\alpha$.  Steps start at $h_0=0.05$ and
double up to $\max(8,a_0/100)$, and an interval that still fails at step $h_0$ is treated as plausible, so the
reported limit is at least the right end of every such interval.  The tail $[a,\infty)$ is checked from $a=2a_0+20$, with $a$ doubled after each failure, and the
limit is reported infinite once $a$ exceeds $10^6$, a conservative answer that does not show the exact limit
to be infinite.  On the data sets of Table~\ref{tab:ten} the interval-checked limit was never below the bisection
limit and exceeded it by at most $0.05$ at $90\%$ and $0.2$ at $99\%$.  With one channel the tail event of a candidate is
$z'\ge z+c(s)(y-y')$, which for $y'<y$ implies $z'\ge z+1$ at every finite $s$.  On $[a,\infty)$ we use this
event in place of $z'\ge z$, which matters only when $z=0$.  A limit needs a median of 13 to 14 interval
bounds; the $90\%$ and $99\%$ limits for the 14{,}000 ten-channel data sets of \S\ref{sec:data} took about $0.08$ seconds per
data set on one graphics processor.

\section{Simulation study}\label{sec:sim}
\subsection{One stratum: the on/off problem}\label{sec:sim-onoff}
All latent limits in this section and the next are those of the raw contour \eqref{eq:pl}, reported as in
\S\ref{sec:empty}.
\begin{table}[!htb]
\centering\small
\caption{On/off problem: exact coverage and median of the $90\%$ upper limit, computed by enumeration
over $(n,y)$.  L, latent conditional method; S, supremum over $b$, discretized to 161 values, of the
distribution function of the profile signed root; A, asymptotic profile likelihood; O, the uniformly
most accurate randomized limit when $b$ is known, a lower bound for any valid limit, whose median is
computed exactly}\label{tab:onoff}
\begin{tabular}{rrr ccc cccc}
\toprule
& & & \multicolumn{3}{c}{coverage} & \multicolumn{4}{c}{median limit}\\
$t$ & $b$ & $s$ & L & S & A & L & S & A & O\\
\midrule
1 & 2 & 3 & 0.953 & 0.929 & 0.886 & 8.23 & 6.95 & 6.70 & 6.50\\
 & 2 & 10 & 0.955 & 0.916 & 0.892 & 17.38 & 15.50 & 14.95 & 15.04\\
 & 10 & 3 & 0.924 & 0.980 & 0.948 & 10.87 & 9.65 & 9.35 & 8.22\\
 & 10 & 10 & 0.936 & 0.919 & 0.897 & 19.27 & 17.80 & 17.25 & 16.32\\
\midrule
3 & 2 & 3 & 0.922 & 0.924 & 0.887 & 7.09 & 6.70 & 6.25 & 6.50\\
 & 2 & 10 & 0.925 & 0.912 & 0.896 & 15.88 & 15.45 & 14.90 & 15.04\\
 & 10 & 3 & 0.913 & 0.969 & 0.928 & 9.11 & 9.30 & 8.45 & 8.22\\
 & 10 & 10 & 0.917 & 0.917 & 0.896 & 17.41 & 16.80 & 16.50 & 16.32\\
\midrule
10 & 2 & 3 & 0.936 & 0.930 & 0.881 & 6.95 & 6.70 & 6.30 & 6.50\\
 & 2 & 10 & 0.918 & 0.914 & 0.893 & 15.42 & 15.45 & 14.85 & 15.04\\
 & 10 & 3 & 0.918 & 0.971 & 0.918 & 8.63 & 9.30 & 8.15 & 8.22\\
 & 10 & 10 & 0.910 & 0.916 & 0.895 & 16.78 & 16.60 & 16.25 & 16.32\\
\bottomrule
\end{tabular}
\end{table}
For one stratum we compare the latent construction with three limits. The first takes the
supremum over $b$, discretized to a grid, of the distribution function of the constrained profile signed
root. The second is the asymptotic profile-likelihood limit
\citep{Rolke2005}, which sets the limit where the constrained signed root equals $-z_\alpha$ and is efficient
to first order but not exactly valid. The third is the uniformly most accurate randomized limit for known $b$,
which bounds every valid limit from below. Table~\ref{tab:onoff} gives exact coverage and median
limits for 12 of the 60 settings; Appendix~\ref{S:onoff} gives all of them. In Table~\ref{tab:onoff} the latent and
discretized supremum limits cover at least $0.910$ and $0.912$, and the asymptotic limit as little as $0.881$; over
all settings the minima are $0.910$, $0.905$ and $0.777$. When the background is measured with moderate precision,
$t\ge3$, the median latent limit in Table~\ref{tab:onoff} is $0.93$ to $1.06$ times the supremum limit and $1.03$ to $1.11$
times the known-background bound, and when $t=1$ it is $1.08$ to $1.18$ times the supremum limit. Over all
settings with $s>0$ these ranges are $0.93$ to $1.07$, $1.02$ to $1.21$ and $1.05$ to $1.24$. With one stratum the supremum is over a single
parameter, and the profile signed root is close to pivotal in it, so the supremum is cheap.

\begin{table}[!htb]
\centering\small
\caption{On/off problem with growing counts, $s=k$ and $b=k$: median over 500 data sets of
$(\sbar-R)/(z_\alpha\sigma k^{1/2})$ for the $90\%$ limit with the unrestricted maximum and with the maximum
restricted to the set \eqref{eq:Rg} with $\gamma_k=1/k$, and their coverage.  Theorem~\ref{thm:cost} predicts the
limits $\kappa$ and $1$.  The Monte Carlo standard error of coverage is about $0.013$}\label{tab:large}
\begin{tabular}{rr r cc cc}
\toprule
& & & \multicolumn{2}{c}{median ratio} & \multicolumn{2}{c}{coverage}\\
$t$ & $\kappa$ & $k$ & unrestricted & restricted & unrestricted & restricted\\
\midrule
1 & 1.155 & 25 & 1.264 & 1.484 & 0.918 & 0.948\\
 &  & 100 & 1.211 & 1.177 & 0.928 & 0.930\\
 &  & 400 & 1.183 & 1.077 & 0.938 & 0.922\\
\midrule
3 & 1.069 & 25 & 1.154 & 1.374 & 0.904 & 0.934\\
 &  & 100 & 1.113 & 1.119 & 0.916 & 0.922\\
 &  & 400 & 1.091 & 1.046 & 0.906 & 0.896\\
\bottomrule
\end{tabular}
\end{table}
The loss at $t=1$ is the inflation that Theorem~\ref{thm:cost} predicts, and Table~\ref{tab:large} checks
the theorem as the counts grow, with $s_0=b_0=1$.  The unrestricted ratio decreases towards $\kappa$, from
$1.26$ to $1.18$ at $t=1$ ($\kappa=1.155$) and from $1.15$ to $1.09$ at $t=3$ ($\kappa=1.069$).  The restricted ratio
decreases towards $1$, reaching $1.08$ and $1.05$ at $k=400$.  At $k=25$ the restricted limit is the longer of
the two.  There $\gamma_k=0.04$ is a large share of the level, and with small counts the background layer
rules out few values of the latent statistic.  Coverage lies between $0.896$ and $0.948$, with Monte Carlo
standard error $0.013$; the restricted limits over-cover at $k=25$, where $\gamma_k$ is large.

\subsection{Several channels}\label{sec:sim-banff}
\begin{table}[t]
\centering\small
\caption{Ten channels with the task-2 constants $t_i=13+2i$, $u_i=45+5i$.  Coverage of the reported upper
intervals $[0,\sbar]$ on all 3000 data sets per row, median $90\%$ upper limit and the median over data sets of the
ratio of the latent limit to the Dempster--Shafer limit at the $90\%$ and $99\%$ levels, on the first 300.  L, latent
conditional method with interval-checked limits; DS, Dempster--Shafer; A, asymptotic profile likelihood; R, modified
likelihood root $r^*$ of \citet{DavisonSartori2008}, with the likelihood root $r$ where $r^*$ cannot be computed.
For L with $s>0$ the plausibility region at the true $s$ excluded it in at most seven more data sets per row than
the interval; at $s=0$ the region contained $0$ in $90.5\%$ of data sets, while every reported interval covers.
Empty regions are reported as limit $0$, and no limit was infinite.  All methods use the same data sets.
Bootstrap standard errors are at most $0.7$ for the median limits and $0.031$ for the median ratios; the binomial
standard error of coverage is at most $0.006$}\label{tab:ten}
\setlength{\tabcolsep}{3.2pt}
\begin{tabular}{r cccc cccc cc cc}
\toprule
& \multicolumn{4}{c}{coverage $90\%$} & \multicolumn{4}{c}{median $90\%$ limit} & \multicolumn{2}{c}{ratio L/DS} & \multicolumn{2}{c}{coverage $99\%$}\\
$s$ & L & DS & A & R & L & DS & A & R & $90\%$ & $99\%$ & L & R\\
\midrule
\multicolumn{13}{l}{\emph{$b_i=0.3$, $\varepsilon_i=0.1$ (challenge truth)}}\\
0 & 1.000 & 1.000 & 1.000 & 1.000 & 3.1 & 4.5 & 2.8 & 3.5 & 0.70 & 0.83 & 1.000 & 1.000\\
1 & 0.905 & 1.000 & 0.964 & 0.842 & 4.6 & 5.5 & 4.0 & 4.7 & 0.83 & 0.90 & 0.999 & 0.993\\
3 & 0.903 & 0.986 & 0.868 & 0.908 & 7.2 & 7.6 & 6.5 & 7.0 & 0.93 & 0.95 & 0.991 & 0.980\\
5 & 0.909 & 0.948 & 0.879 & 0.908 & 9.9 & 10.2 & 9.2 & 9.6 & 0.96 & 0.97 & 0.993 & 0.986\\
10 & 0.918 & 0.929 & 0.895 & 0.906 & 17.0 & 17.3 & 16.4 & 16.7 & 0.99 & 0.99 & 0.994 & 0.991\\
15 & 0.923 & 0.930 & 0.901 & 0.908 & 22.3 & 22.5 & 21.7 & 21.9 & 0.99 & 0.99 & 0.993 & 0.992\\
25 & 0.907 & 0.911 & 0.888 & 0.892 & 34.1 & 34.1 & 33.0 & 33.1 & 0.99 & 0.99 & 0.990 & 0.988\\
\midrule
\multicolumn{13}{l}{\emph{$b_i=0.3$; $\varepsilon_i=0.2$ ($i\le5$), $0.02$ ($i>5$)}}\\
0 & 1.000 & 1.000 & 1.000 & 1.000 & 2.8 & 3.7 & 2.0 & 2.2 & 0.78 & 0.90 & 1.000 & 1.000\\
1 & 0.907 & 1.000 & 0.916 & 0.830 & 4.0 & 4.7 & 3.2 & 3.4 & 0.86 & 0.93 & 0.999 & 0.995\\
3 & 0.902 & 0.974 & 0.870 & 0.882 & 6.7 & 7.2 & 6.0 & 6.1 & 0.90 & 0.94 & 0.990 & 0.980\\
5 & 0.910 & 0.946 & 0.889 & 0.898 & 9.4 & 10.0 & 8.8 & 9.0 & 0.96 & 0.97 & 0.991 & 0.991\\
10 & 0.915 & 0.935 & 0.890 & 0.891 & 15.3 & 15.8 & 14.7 & 14.9 & 0.96 & 0.97 & 0.990 & 0.987\\
15 & 0.911 & 0.928 & 0.886 & 0.889 & 23.2 & 23.8 & 22.5 & 22.6 & 0.98 & 0.98 & 0.991 & 0.988\\
25 & 0.908 & 0.918 & 0.882 & 0.885 & 34.0 & 34.9 & 33.5 & 33.6 & 0.99 & 0.99 & 0.990 & 0.989\\
\bottomrule
\end{tabular}
\end{table}
With several channels we compare the latent construction with the Dempster--Shafer limits of
\citet{Edlefsen2009}, computed exactly from their formulas, and with the asymptotic profile-likelihood
limit, in which each channel's nuisance parameters are profiled out in closed form. We also compare it with the upper limit
from the modified likelihood root $r^*$ of \citet{DavisonSartori2008}, computed from their formulas with
the likelihood root $r$ in place of $r^*$ where the higher-order quantities cannot be computed. We call
these $r^*/r$ limits; Appendix~\ref{S:rstar} states when $r$ is used and checks the implementation
against the examples of \citet{DavisonSartori2008}. With several channels the
latent construction uses interval-checked limits and, throughout, the unrestricted maximum, $\gamma=0$, because with a few counts per
channel the sets \eqref{eq:Rg} exclude few values. All methods are applied to the
same data sets.

We first consider ten channels with the constants of the Banff challenge, $t_i=13+2i$ and $u_i=45+5i$,
at the challenge's nuisance values $b_i=0.3$, $\varepsilon_i=0.1$ and at a heterogeneous truth
(Table~\ref{tab:ten}).  The median over data sets of the ratio of the latent to the Dempster--Shafer
limit is $0.70$ to $0.99$ at the challenge truth and $0.78$ to $0.99$ at the heterogeneous truth, with
bootstrap standard errors of at most $0.03$.  The gain is concentrated at small $s$, where the
Dempster--Shafer limits over-cover.  At $s=25$ the two median limits differ by less than their standard
errors.  For
$s\ge10$ the asymptotic limit is $1$ to $4\%$ shorter but covers only $0.88$ to $0.90$.  At $s=0$ a lower bound is available.  If every $b_i$ and $\varepsilon_i$ were known, the uniformly most
accurate randomized limit based on $\sum_in_i\sim\Pois(s+3)$ would be stochastically smallest among valid
limits.  Its median, which can be computed exactly, is $2.88$ at $90\%$ and $6.17$ at $99\%$.  Over all 3000 data
sets, of which Table~\ref{tab:ten} uses the first 300, the median latent limits are $2.99$ and $6.58$, with bootstrap standard errors $0.06$ and $0.08$, so the
latent limit is within $4\%$ and $7\%$ of this bound.  The comparison is between distributions of limits, not a
bound for every data set, and it is specific to this design rather than a consequence of Theorem~\ref{thm:many}.

We now turn to the other limits.  Of the approximate limits, the $r^*/r$ limits come closest to nominal
coverage, but they are not exact.  At $s=1$ the $90\%$ limit covered $0.842$ at the challenge truth and $0.830$ at
the heterogeneous truth, because in $27\%$ of the data sets, mostly with a zero count, $r^*$ could not be computed
and the likelihood root $r$, used there as in \citet{DavisonSartori2008}, covered $0.42$ of them.  At the challenge
truth and $s\ge3$ the $r^*/r$ limits covered $0.892$ to $0.908$ and were $2$ to $3\%$ shorter than the latent ones.
The latent limits depend on the statistic: with equal weights they covered $0.937$ at $s=3$, and setting
$\eta=0.2$ lowers this to $0.904$ and the median ratio to Dempster--Shafer from $0.971$ to $0.925$.  Among the
supremum-based constructions we could compute for ten channels, the best was $20$ to $26\%$ longer than Dempster--Shafer at
$s\le3$, where the latent limit is $7$ to $30\%$ shorter.  Scans over 280 ten-channel and 1148 two-channel nuisance
values found no cell more than three standard errors below nominal.  The appendices give the
details of these comparisons, the results for two channels and the behaviour of the regions at $s=0$.

\begin{table}[t]
\centering\small
\caption{Many strata: median, over the data sets with a positive point estimate and $\sbar^{\,o}>\hat s_N$ (95 to
100 of 100 per cell), of $(\sbar-\hat s_N)/(\sbar^{\,o}-\hat s_N)$, where $\sbar^{\,o}$ is the limit at
the true value of the latent statistic, for the limit at the extreme split of Theorem~\ref{thm:many}
(ext) and for the recursion of Proposition~\ref{prop:recursion} (rec), against $\kappa_N$; limits by bisection, which on the data sets of Table~\ref{tab:ten} were at most $0.05$ below the interval-checked limits at $90\%$.  Each design has $N$ channels with
$b_i=0.3$, $\varepsilon_i=0.1$ and weights $w_i=1+0.2\phi_i$; challenge constants repeated in blocks of ten.  Grids of
$2^{15}$ points for $N=10$ and $2^{16}$ for $N=50$.  Bootstrap standard errors are at most $0.006$ for ext and $0.011$
for rec}\label{tab:many}
\begin{tabular}{l r ccc c ccc}
\toprule
& & \multicolumn{3}{c}{$s=5$} && \multicolumn{3}{c}{$s=20$}\\
design & $N$ & $\kappa_N$ & ext & rec && $\kappa_N$ & ext & rec\\
\midrule
challenge constants & 10 & 1.005 & 1.016 & 1.053 && 1.012 & 1.015 & 1.071\\
 & 50 & 1.005 & 1.007 & 1.023 && 1.012 & 1.012 & 1.049\\
$t_i=3.3$, $u_i=10$ & 10 & 1.026 & 1.075 & 1.154 && 1.039 & 1.044 & 1.160\\
 & 50 & 1.026 & 1.049 & 1.095 && 1.039 & 1.046 & 1.142\\
$t_i=1$, $u_i=100$ & 10 & 1.193 & 1.153 & 1.198 && 1.238 & 1.191 & 1.230\\
 & 50 & 1.193 & 1.173 & 1.227 && 1.238 & 1.215 & 1.262\\
\bottomrule
\end{tabular}
\end{table}
Table~\ref{tab:many} checks Theorem~\ref{thm:many}.  For each data set it compares the limit at the true
latent statistic, $\sbar^{\,o}$, with two others.  The first comes from the conditional $p$-value at the extreme
split of Theorem~\ref{thm:many}; it is a lower bound on the exact maximum and equals it to first order.  The
second comes from the recursion of \S\ref{sec:computation}, which the method uses.  The ratio at the extreme
split approaches $\kappa_N$ as $N$ grows.  At the challenge constants it is $1.007$ and $1.012$ at $N=50$, against
$\kappa_N=1.005$ and $1.012$, and with $t_i=1$, $u_i=100$ it is $1.17$ to $1.22$, against $1.19$ and $1.24$.  Relative to the extreme split, the
recursion lengthened $\sbar-\hat s_N$ by a further $3$ to $11\%$ at $N=10$ and $2$ to $9\%$ at $N=50$.  Since the extreme
split is a lower bound on the exact maximum, these figures bound the excess of the recursion from above.  Both
limits use the same grid.  The excess therefore comes mainly from relaxing fixed latent vectors to choices that
respond to earlier reference outcomes, and it did not shrink from $N=10$ to $N=50$.  Theorem~\ref{thm:many}
therefore describes the exact maximum rather than the recursion, whose further cost is a separate matter.  At the challenge constants
with $N=10$, the design of Table~\ref{tab:ten}, the median computed limit was $2\%$ longer than the median
limit at the true latent statistic, $9.75$ against $9.54$ at $s=5$ and $28.21$ against $27.67$ at $s=20$.
Likelihood-based limits fail in the poorly calibrated design.  With $t_i=1$, $u_i=100$ and $s=5$, the $90\%$
limit from the likelihood root $r$ covered $0.662$ of 1000 data sets with $N=10$ and $0.490$ with $N=50$, as the
inconsistency of the profile estimator in \S\ref{sec:theory} predicts, and $r^*$ could not be computed
because most background counts are zero.  The latent limits are exact for every $N$.

\section{The Banff challenge data}\label{sec:data}
\subsection{The data}\label{sec:data-files}
The challenge distributed data for three tasks, without the values used to generate them, and
participants returned limits for every data set \citep{Heinrich2006,Heinrich2008}.  Task~1a is a single channel with
$t=33$ and $u=100$, so the background and efficiency are calibrated by large auxiliary counts.  Its archived
file has 60{,}229 data sets.  Task~1b, a single channel with $t=3.3$ and $u=10$, is not a sample.  Its 39{,}700
rows form a grid, every $n=0,\dots,49$ for each of 794 pairs $(y,z)$ with $z\le30$, supplied so that coverage
could be evaluated \citep[\S2.1]{Edlefsen2009}.  Task~2 has ten channels with $t_i=13+2i$ and $u_i=45+5i$ and
70{,}000 data sets.  \citet{Heinrich2008} evaluated coverage at $b=3$, $\varepsilon=1$ for the single-channel tasks
and at $\varepsilon_i=0.1$, with $b_i$ near $0.3$, for task~2, and the sample means of the calibration counts agree
with these values (Appendix~\ref{S:files}).  We computed latent and Dempster--Shafer limits for every data set
of task~1a, for every point of the box $n\le60$, $y,z\le40$, which contains the task-1b grid, and for every
fifth data set of task~2, 14{,}000 in all.  With one channel the conditional $p$-value is an exact
one-dimensional sum, and no grid is needed.

In the first data set of task~2, listed in Appendix~\ref{S:files}, only six channels have main counts, and $\prod_i(n_i+1)=192$ latent splits are compatible with the data.
The plausibility is $0.542$, $0.099$, $0.010$ and $0.001$ at $s=5,10,15,20$, and the interval-checked limits are $10.03$
at $90\%$ and $14.96$ at $99\%$, after 13 and 12 interval bounds.  The Dempster--Shafer limits are $11.97$
and $17.21$.

\subsection{One channel: tasks~1a and~1b}\label{sec:task1}
\begin{table}[t]
\centering\small
\caption{Task~1b design, $t=3.3$, $u=10$: exact coverage computed from the limits on the box $n\le60$,
$y,z\le40$, with the probability outside the box, at most $5\times10^{-5}$, counted as non-coverage.  Minimum
coverage over $b\in\{0.3,1,3,6\}$ and 40 values of $s$ in $(0,25/\varepsilon]$; and the median over $s$ of the ratio of median $90\%$ limits, with its range
over $b$; at $\varepsilon=0.1$ the median Dempster--Shafer limit is infinite.  L, latent conditional method; S, the
construction that conditions on $n+y+z$ and takes the supremum over $\varepsilon/b$, discretized to 4001 values and the
two endpoints, of the conditional distribution function of the profile signed root; DS, Dempster--Shafer; R,
modified likelihood root $r^*$ of \citet{DavisonSartori2008}, with $r$ where $r^*$ cannot be computed}\label{tab:task1b}
\setlength{\tabcolsep}{3.2pt}
\begin{tabular}{l cccc cccc ccc}
\toprule
& \multicolumn{4}{c}{min.\ coverage $90\%$} & \multicolumn{4}{c}{min.\ coverage $99\%$} &
\multicolumn{3}{c}{ratio of medians}\\
$\varepsilon$ & L & S & DS & R & L & S & DS & R & L/DS & L/S & L/R\\
\midrule
0.1 & 0.919 & 0.919 & 0.986 & 0.850 & 0.992 & 0.992 & 0.999 & 0.984 & -- & 1.07--1.15 & 1.78--2.13\\
0.3 & 0.914 & 0.910 & 0.971 & 0.801 & 0.992 & 0.991 & 0.998 & 0.980 & 0.41--0.47 & 1.01--1.07 & 1.11--1.23\\
1 & 0.909 & 0.908 & 0.948 & 0.800 & 0.992 & 0.991 & 0.996 & 0.977 & 0.84--0.88 & 1.01--1.02 & 1.04--1.08\\
2 & 0.905 & 0.906 & 0.936 & 0.793 & 0.991 & 0.991 & 0.995 & 0.973 & 0.92--0.95 & 1.01--1.02 & 1.03--1.06\\
\bottomrule
\end{tabular}
\end{table}
\begin{figure}[t]
\centering\includegraphics[width=\textwidth]{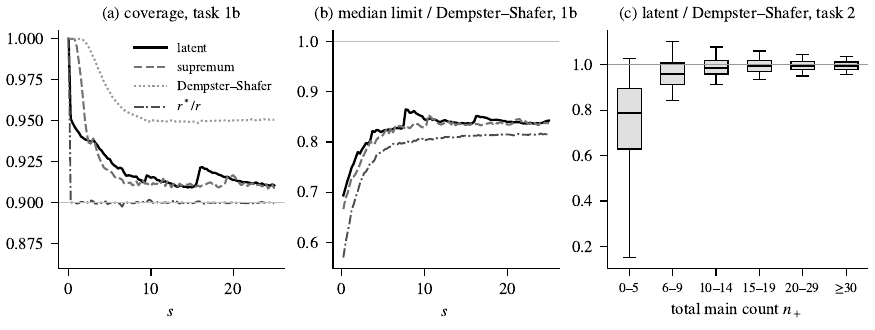}
\caption{(a) Exact coverage of the $90\%$ limits on the task-1b design at $b=3$, $\varepsilon=1$:
latent (solid), supremum construction S of Table~\ref{tab:task1b} (dashed), Dempster--Shafer
(dotted) and $r^*/r$ (dash-dotted).  (b) Median $90\%$ limit divided by the Dempster--Shafer median, same setting.  (c) Task~2,
14{,}000 data sets: ratio of the latent to the Dempster--Shafer $90\%$ limit by total main count $n_+$;
boxes show quartiles and whiskers the $5\%$ and $95\%$ quantiles.}\label{fig:challenge}
\end{figure}
Because we computed the task-1b limits on the whole box, we can compute their coverage exactly for any
nuisance value, by summing Poisson probabilities over the box and counting the probability outside
it as non-coverage, so that the reported coverage is a lower bound.  Table~\ref{tab:task1b} gives the results over 16 nuisance values, and
Fig.~\ref{fig:challenge}(a,b) shows coverage and median limits at $b=3$, $\varepsilon=1$.  For comparison we
include a supremum-based construction for one channel.  Given $M=n+y+z$, the data are trinomial with
probabilities proportional to $(1+\rho s,\,t,\,u\rho)$, $\rho=\varepsilon/b$, and the construction takes the
supremum over $\rho$ of the conditional distribution function of the constrained profile signed root,
discretized to $\rho=0$, $\rho=\infty$ and 4001 log-spaced values from $3.3\times10^{-6}$ to $3.3\times10^4$.

The latent limits cover at least $0.905$ at $90\%$ and $0.991$ at $99\%$ in every setting, and the
Dempster--Shafer limits at least $0.936$ and $0.995$.  When $\varepsilon\ge1$, so that $z$ has mean at least
$10$, the median latent limit is $5$ to $16\%$ shorter than the Dempster--Shafer median.  The differences
are larger when $z$ is small.  On the box the Dempster--Shafer limit is infinite exactly when $z\le1$,
whereas the latent limit is finite whenever $z\ge1$ and, with $z=0$, unless the conditional binomial test of
\S\ref{sec:z0} rejects, which happens at 120 of the 2501 such points at the $90\%$ level.  At
$\varepsilon=0.3$,
where $\pr(z\le1)=0.199$, the median latent limit is less than half the Dempster--Shafer median, and at
$\varepsilon=0.1$ the Dempster--Shafer median is infinite.  The supremum construction has nearly the same
length as the latent one: the latent median is $1$ to $2\%$ longer when $\varepsilon\ge1$ and $1$ to $15\%$
longer when $\varepsilon\le0.3$.  The $r^*/r$ limits are shorter, by $3$ to $8\%$ in median when $\varepsilon\ge1$, $10$ to $19\%$
when $\varepsilon=0.3$ and about half when $\varepsilon=0.1$, but they are not exact (Table~\ref{tab:task1b}).  At each $90\%$ minimum, at least
$95\%$ of the non-coverage came from points at which $r$ was used.  At $b=3$, $\varepsilon=1$, the setting of
Fig.~\ref{fig:challenge}(a,b), their coverage stayed above $0.897$.

In task~1a the auxiliary counts have means near 100, so the background and efficiency are each
measured to about $10\%$.  The latent $90\%$ limit was finite on all 60{,}229 data sets, zero on 186, and
shorter than the Dempster--Shafer limit on every one.  The median ratio is $0.974$ at $90\%$ and $0.976$
at $99\%$, with quartiles $0.969$ and $0.978$ at $90\%$, and $0.884$ on the 7876 data sets with $n\le5$.

\subsection{Ten channels: task~2}
In task~2 no latent limit was infinite, and 55 of the 14{,}000 limits at $90\%$, and none at $99\%$, were
zero.  The median ratio of the latent limit to the Dempster--Shafer limit is $0.986$ at $90\%$ and $0.987$
at $99\%$, with interquartile ranges $0.95$ to $1.01$ and $0.96$ to $1.01$, and the latent limit is the
shorter one on $64\%$ of data sets.  The gain depends on the total main count $n_+=\sum_in_i$, as
Fig.~\ref{fig:challenge}(c) shows; the median ratio is $0.786$ for the 1689 data sets with $n_+\le5$ and between
$0.961$ and $0.996$ for larger $n_+$.  When at most five events are seen the latent limit is about $21\%$ shorter in median.  For twenty or
more events the two medians agree to within $1\%$.  In this file every data set has $\sum_iz_i\ge41$, so the efficiency is well
calibrated in total, and the differences come from the main counts.

\section{Discussion}\label{sec:discussion}

This paper gives exact finite-sample upper limits for a signal shared by Poisson channels with
channel-specific nuisance parameters.  Validity rests on a nuisance-free conditional law given latent
sufficient statistics and a maximum over the compatible latent values, and it holds for every sample size.
Efficiency is a first-order matter: a conditionally centred ordering keeps the cost of the maximum small,
and two asymptotic analyses quantify that cost.  A conservative recursion makes the computation practical.
The limits remain conservative through the discreteness of the conditional law, the maximum and its
computational bound, and these costs motivate the directions below.

One direction is to reduce conservativeness without losing exact validity. Theorem~\ref{thm:many} suggests
choosing weights for the upper limit rather than for the estimator, but the optimal weights depend on the
nuisance parameters; weights that are functions of the channel totals keep validity, but their efficiency
needs a new argument. Restricting the latent counts jointly might reduce $\kappa_N$, which per-channel
restrictions do not remove, and constructing such a restriction with exact coverage is open. A related question is how to
combine the channel information once the latent totals are fixed. Conditional inferential models
\citep{MartinLiu2015cond} condition on auxiliary features before predicting the component that carries the
signal. By the argument of Theorem~\ref{thm:valid}, a conditional contour valid at every fixed latent value stays valid after the maximum, but a reduction that is effective when the latent totals are known need not remain so
after the maximum.

A second direction concerns ordering and computation together.  Likelihood-based orderings, recomputed on
every reference outcome, could be calibrated under the same conditional laws, but they may lose the
additive structure that the recursion uses.  A strictly increasing transformation of the present statistic
leaves its exact tail probabilities unchanged, so an improvement needs a different ordering.  For the
present ordering, the smallest bound over several channel orders, or branch-and-bound and
meet-in-the-middle searches, could reduce the computational excess reported in Appendix~\ref{S:num}.  Their value should be judged by the resulting limits as well as by their cost.

More broadly, the construction suggests seeking complete-data representations specifically to expose
Neyman structure: they must reproduce the observed model and contain a latent statistic given which the data
have a nuisance-free law that still carries information about the parameter, with tractable compatible values.
Bounded completeness supports the characterization of similar tests, whereas nuisance-free conditioning
suffices for validity.  Different completions of the same model can give different efficiency, so a general
methodology needs principles for choosing among them.  Misclassified counts with calibration
data and mixtures of known components are candidate settings; shared nuisance parameters may require joint
conditioning statistics, and continuous observations a support-based formulation of compatibility.  These
questions lead to signal-detection models in which latent labels coexist with shared nuisance parameters.

The analyses behind the Higgs boson discovery \citep{ATLAS2012,CMS2012} use signal-plus-background
likelihoods with distributions of reconstructed masses and other event features, and nuisance parameters
shared across categories.  Unobserved event labels give a natural complete-data representation, and with
known feature densities the conditional law given $(T_s,T_b)$ would remain free of $b$ and $\varepsilon$.  We have not
developed this extension.  Uncertain shapes, shared systematic effects, tests of $s=0$ and scans over the mass
would need new conditional laws, orderings and calibration.  The released CMS discovery model
\citep{CMS2024} gives a concrete setting.

\bibliographystyle{biometrika}
\bibliography{refs}

\clearpage
\appendix
\section*{Appendices}
The appendices include all proofs, further results for ten channels, the formal inferential-model reading of \S\ref{sec:empty} and the numerical
checks of the computed limits. It also includes the comparison of statistics and weights, the decomposition of
the remaining over-coverage, the supremum-based and randomized constructions, the implementation of the
$r^*/r$ limits, the identification of
the values used to generate the challenge files, the nuisance scans and the full on/off enumeration.

\section{Proofs}\label{S:proofs}
\begin{proof}[Proof of Theorem~\ref{thm:neyman}]
Let $h(t)=\E_{Q_{\theta,t}}\phi$, which is free of $\lambda$ by (A1) and bounded.  Then
$\E_{\theta,\lambda}\phi(X)=\E_{\theta,\lambda}h(T)$.  If this equals $\alpha$ for all $\lambda$, bounded completeness
gives $h(T)=\alpha$ almost surely; the converse is immediate.
\end{proof}

\begin{proof}[Proof of Theorem~\ref{thm:valid}]
With probability one $Q_{\theta,T}(\{X\})>0$, so $T\in C_\theta(X)$ and $\pl_X(\theta)\ge p_{\theta,T}(X)$.  Given
$T=t$, $X$ has distribution $Q_{\theta,t}$, under which $p_{\theta,t}(X)$ is the upper-tail $p$-value of
$S_{\theta,t}(X)$ under its own distribution and so satisfies $Q_{\theta,t}\{p_{\theta,t}(X)\le\alpha\}\le\alpha$.
Averaging over $T$ gives $\pr_{\theta,\lambda}\{p_{\theta,T}(X)\le\alpha\}\le\alpha$, and the claim for $\pl$ follows.  For
$\pl^\gamma$, if $\alpha<\gamma$ the event $\{\pl^\gamma_X(\theta)\le\alpha\}$ is empty, because $\pl^\gamma\ge\gamma$.  Otherwise, on the event
$T\in R_\gamma(X)$ we have $\pl^\gamma_X(\theta)\ge\min\{1,\gamma+p_{\theta,T}(X)\}$, so
$\pr\{\pl^\gamma_X(\theta)\le\alpha\}\le\pr\{T\notin R_\gamma(X)\}+\pr\{p_{\theta,T}(X)\le\alpha-\gamma\}\le\gamma+(\alpha-\gamma)$.
\end{proof}

\begin{proof}[Proof of Theorem~\ref{thm:cost}]
Write $\pi=t/(1+t)$.  Given $T=\tau$, a copy of $R$ is $R'=N+\tau-Y(1+t)/t$ with $N\sim\Pois(s)$ and
$Y\sim\Bin(\tau,\pi)$ independent, so $p_{s,\tau}=\pr(R'\le R\mid T=\tau)$ and, by
Proposition~\ref{prop:onoff-centred}, $R'$ has mean $s$ and variance $v(s,\tau)=s+\tau/t$.  Writing $N$ as a sum
of $\lceil s\rceil$ independent Poisson variables and $Y$ as a sum of $\tau$ Bernoulli variables, the
Berry--Esseen theorem gives, for $s\ge1$,
\begin{equation}\label{eq:BE}
\sup_{r,\tau}\bigl|\pr(R'\le r\mid T=\tau)-\Phi\{(r-s)v(s,\tau)^{-1/2}\}\bigr|\le c_ts^{-1/2},
\end{equation}
with $c_t$ depending only on $t$.

Fix $\zeta>0$.  Since $n\sim\Pois\{k(s_0+b_0)\}$ and $y\sim\Pois(ktb_0)$, Chebyshev's inequality gives $M$ such that, for
every $k$, $|n-k(s_0+b_0)|$, $|y-ktb_0|$ and $|R-ks_0|$ are at most $Mk^{1/2}$ with probability at least $1-\zeta$.  We
argue on this event, with $I_k=\{s:|s-ks_0|\le2M'k^{1/2}\}$ and $M'>M+z_\alpha\sigma\kappa$; because $\zeta$ is arbitrary, the
conclusions hold in probability.

Unrestricted maximum.  The compatible values are $\tau\in[y,y+n]$.  For $s\in I_k$ with $s\ge R$, the
approximation $\Phi\{(R-s)v(s,\tau)^{-1/2}\}$ is non-decreasing in $\tau$, so by \eqref{eq:BE}
$\pl(s)=\Phi\{(R-s)v(s,y+n)^{-1/2}\}+O(k^{-1/2})$ uniformly on $I_k$, and
$v(s,y+n)=k\{s_0+(tb_0+s_0+b_0)/t\}+O(k^{1/2})=k\sigma^2\kappa^2+O(k^{1/2})$.  For $s\le R$, $\pl(s)\ge1/2-O(k^{-1/2})$.
The function $\pl$ is continuous and non-increasing, so $\sbar_k$ solves $\pl(\sbar_k)=\alpha$, and
$\sbar_k-R=z_\alpha\sigma\kappa k^{1/2}\{1+o_p(1)\}$, which lies in $I_k$.

Restricted maximum.  If $\tau\in R_\gamma(x)$ then $y$ is in neither $\gamma/2$ tail of $\Bin(\tau,\pi)$.  By
Bernstein's inequality this implies $|y-\pi\tau|\le\{2\tau\pi(1-\pi)\log(4/\gamma)\}^{1/2}+\log(4/\gamma)$.  Since
compatible $\tau$ are at most $y+n=O_p(k)$ and $\log(1/\gamma_k)=o(k)$, every $\tau$ in the restricted set
satisfies $\tau=y/\pi+o_p(k)=kb_0(1+t)+o_p(k)$, and the set contains the true $T$ with probability at least
$1-\gamma_k\to1$.  The argument above then applies with $v(s,\tau)=k\sigma^2\{1+o_p(1)\}$ for every candidate,
and with level $\alpha-\gamma_k\to\alpha$, so $\sbar^\gamma_k-R=z_\alpha\sigma k^{1/2}\{1+o_p(1)\}$.  Finally $\operatorname{var}(R)=s+b+b/t=k\sigma^2$,
and $R$ is the maximum likelihood estimator of $s$ when $R>0$, so $k\sigma^2$ is the inverse of the efficient
information.
\end{proof}

\begin{proof}[Proof of Theorem~\ref{thm:many}]
Constants $c,C>0$ depend only on the compact set, $s_0$ and $\alpha$.  Write $M_i=n_i+y_i+z_i$, $a_i(s)=u_i/(s+u_i)$
and $J=[s_0-\delta,s_0+\delta]$ with $0<\delta<s_0/2$.  The counts have moments of every order bounded uniformly in
$i$, so with probability tending to one $cN\le\sum_iz_i$, $\sum_iM_i\le CN$, $\sum_iM_i^3\le CN$ and
$\max_iM_i\le C\log N$.

Estimating function.  By the identity $z_i+c_i(s)y_i-u_iM_i/(s+u_i)=-a_i(s)r_i(s)$, the observed value of
\eqref{eq:score} minus $m_s(x)$ of \S\ref{sec:resid} is $-D_N(s)$.  Since $\E r_i(s)=\varepsilon_i(s_0-s)$ and
$\operatorname{var}\{r_i(s_0)\}=v_i$, $D_N(s_0)$ has mean zero and variance $\sum_iw_i^2a_i^2v_i$.  Its derivative is
$D_N'(s)=-\sum_iw_i\{z_i/(s+u_i)+u_ir_i(s)/(s+u_i)^2\}$, and the law of large numbers, applied on a finite grid
and extended by Lipschitz continuity in $s$, gives $N^{-1}D_N'(s)=-N^{-1}\sum_iw_ia_i\varepsilon_i+O(\delta)+o_p(1)$
uniformly on $J$.  For $\delta$ small, $D_N$ is therefore strictly decreasing on $J$ with probability tending
to one, its root $\hat s_N$ in $J$ satisfies $\hat s_N-s_0=O_p(N^{-1/2})$, and for $s=\hat s_N+xN^{-1/2}$,
$|x|\le K$, $D_N(s)=-xN^{-1/2}\sum_iw_ia_i\varepsilon_i\{1+o_p(1)\}$.

Conditional variances.  For a compatible split $\nu$, Proposition~\ref{prop:resid} gives the conditional
variance $V_\nu(s)=\sum_iw_i^2a_i(s)^2\{sT_{s,i}/u_i+T_{b,i}/t_i\}$, which is separable and linear in each $\nu_i$
with slope $w_i^2a_i(s)^2(1/t_i-s/u_i)$.  Its maximum $V_{\max}(s)$ over compatible splits takes $\nu_i=n_i$
when $1/t_i>s/u_i$ and $\nu_i=0$ otherwise, and exceeds the value $V_{\rm true}(s)$ at the true split by
$\sum_iw_i^2a_i(s)^2|1/t_i-s/u_i|\,n_i^s$ or $n_i^b$ accordingly.  Because $\E T_{s,i}=\varepsilon_i(s_0+u_i)$ and
$\E T_{b,i}=b_i(1+t_i)$, the law of large numbers gives, uniformly on $J$,
$N^{-1}V_{\rm true}(s)=N^{-1}\sum_iw_i^2a_i^2v_i+O(\delta)+o_p(1)$ and
$N^{-1}V_{\max}(s)=N^{-1}\sum_iw_i^2a_i^2(v_i+g_i)+O(\delta)+o_p(1)$, and at $s=\hat s_N+O_p(N^{-1/2})$ the $O(\delta)$
terms are $o_p(1)$.  Since $sT_{s,i}/u_i+T_{b,i}/t_i\ge\min(s/u_i,1/t_i)M_i$, also $V_\nu(s)\ge cN$ for all $\nu$
and $s\in J$.

Normal approximation.  Given the latent statistic, the statistic minus $m_s(x)$ is a sum of $N$
independent mean-zero terms, the $i$th bounded by $CM_i$, so by the Berry--Esseen theorem
\[
\bigl|p_\nu(s)-\Phi\{D_N(s)V_\nu(s)^{-1/2}\}\bigr|\le C\sum_iM_i^3\,V_\nu(s)^{-3/2}=O_p(N^{-1/2})
\]
uniformly in $\nu$ and $s\in J$.  Where $D_N(s)<0$, $\Phi\{D_N(s)V^{-1/2}\}$ increases with $V$, so
$\pl_x(s)=\Phi\{D_N(s)V_{\max}(s)^{-1/2}\}+O_p(N^{-1/2})$; where $D_N(s)\ge0$, $\pl_x(s)\ge1/2-O_p(N^{-1/2})$.

Locating the limit.  Combining the three steps, for $s=\hat s_N+xN^{-1/2}$ with $0\le x\le K$,
$\pl_x(s)=\Phi\{-xN^{-1/2}/(\tau_N\kappa_N)\}+o_p(1)$ uniformly in $x$, and $N^{1/2}\tau_N\kappa_N$ is bounded above
and below.  On $[\hat s_N+KN^{-1/2},s_0+\delta]$, $D_N(s)\le-c(s-\hat s_N)N$ and $V_{\max}(s)\le CN$, so
$\pl_x(s)\le\Phi(-cK)+o_p(1)$.  As $\alpha<1/2$, for every $\zeta>0$ and $K$ large, with probability tending to one
$\pl_x>\alpha$ at $\hat s_N+(1-\zeta)z_\alpha\tau_N\kappa_N$ and $\pl_x<\alpha$ on
$[\hat s_N+(1+\zeta)z_\alpha\tau_N\kappa_N,\,s_0+\delta]$.

Large $s$.  For $s>s_0+\delta$ write
$-D_N(s)=(s-s_0)\sum_iw_iz_i/(s+u_i)-\sum_iw_ia_i(s)r_i(s_0)$.  The first term is at least $cN$.  The second is
$o_p(N)$ uniformly in $s$: on a finite grid by the law of large numbers, between grid points because
$a_i(s)$ is Lipschitz in $s$, and beyond the grid because $a_i(s)\le C/s$ and $\sum_i|r_i(s_0)|\le CN$.  Hence
$-D_N(s)\ge cN$ for all $s>s_0+\delta$ with probability tending to one.  Bernstein's inequality for the
conditional sum, whose variance is at most $CN$ and whose terms are bounded by $C\log N$, then gives
$p_\nu(s)\le\exp(-cN/\log N)$ for every compatible $\nu$ and $s>s_0+\delta$, so $\pl_x<\alpha$ there.  Hence
$\sbar_N=\hat s_N+z_\alpha\tau_N\kappa_N\{1+o_p(1)\}$.  The same argument with the single split at the true value
of the latent statistic, and $V_{\rm true}$ in place of $V_{\max}$, gives the result for $\sbar^{\,o}_N$.
\end{proof}

Proofs of the propositions.

\begin{proof}[Proof of Proposition~\ref{prop:onoff-centred}]
Given $T=\tau$, $n=n^s+\tau-y$ with $y\sim\Bin\{\tau,t/(1+t)\}$ independent of $n^s\sim\Pois(s)$, so
$R=n^s+\tau-y(1+t)/t$, with mean $s+\tau-\tau=s$ and variance $s+\tau t(1+t)^2/\{(1+t)^2t^2\}=s+\tau/t$.
\end{proof}

\begin{proof}[Proof of Proposition~\ref{prop:resid}]
$\E z_i=T_{s,i}u_i/(s+u_i)$ and $c_i(s)\E y_i=T_{b,i}u_i/(s+u_i)$; add and use $T_{s,i}+T_{b,i}=M_i$.  The variances
are $T_{s,i}u_is/(s+u_i)^2$ and $c_i(s)^2T_{b,i}t_i/(1+t_i)^2=T_{b,i}u_i^2/\{(s+u_i)^2t_i\}$.
\end{proof}

\begin{proof}[Proof of Proposition~\ref{prop:complete}]
Since $\pl^E_x\ge\pl_x$, calibration follows from Theorem~\ref{thm:valid}, and $\pl^E_x=1$ on $M_x$.  On $M_x$ both $\pl^E_x$
and $\pl_x/m_x$ equal one, and elsewhere $\pl^E_x=\pl_x\le\pl_x/m_x$ because $m_x\le1$.  If $m_x>\alpha$, then $M_x$
lies in $\{s:\pl_x(s)>\alpha\}$ and the two regions coincide; otherwise that region is empty and the completed
region is $M_x$.
\end{proof}

\begin{proof}[Proof of Proposition~\ref{prop:recursion}]
For fixed $t$, independence gives
\[
p_{\theta,t}(x)=\E\,g_{N+1}\Bigl(\sum_iE_i\Bigr)=\E_{1}\cdots\E_{N}\,g_{N+1}\Bigl(\sum_iE_i\Bigr),
\]
the expectations taken unit by unit.  Replacing each inner expectation by its maximum over the unit's
candidates, from $k=N$ down to $1$, can only increase the value, which gives $g_1(0)\ge p_{\theta,t}(x)$ for every
$t\in C_\theta(x)$.  Each $g_k$ is an average of non-increasing functions, hence non-increasing.  For the grid
version, induct from $k=N$: rounding an atom down replaces $g_{k+1}(c+e)$ by $g_{k+1}$ at a smaller argument,
which is no smaller; arguments below the grid are bounded by $1\ge g_{k+1}$; arguments above the grid are
bounded by the edge value; and the running minimum from the left of an upper bound for a non-increasing
function is still an upper bound.
\end{proof}

\begin{proof}[Proof of Proposition~\ref{prop:cert}]
For $s\in[s_a,s_b]$, $c_i(s)$ lies between $c_i(s_b)$ and $c_i(s_a)$, so $E_i^-\le E_i(s)$ atom by atom.
Suppose $g^-_{k+1}\ge g_{k+1}(\cdot\,;s)$ with $g^-_{k+1}$ non-increasing.  Then
$\E_sg_{k+1}(c+E_k(s);s)\le\E_sg^-_{k+1}(c+E_k^-)$, the expectation of a function that is non-decreasing in
$z_k'$.  The law $\Bin\{T_{s,k},u_k/(s+u_k)\}$ of $z_k'$ is stochastically largest at $s=s_a$, and the law of
$y_k'$ does not involve $s$, so the expectation is at most its value at $s_a$.  Maximize over the
candidates and induct.
\end{proof}

\begin{proof}[Proof of Proposition~\ref{prop:z0}]
Take $\varepsilon_i=\kappa_i\eta$ and $s=c/\eta$, and let $\eta\downarrow0$.  The law of $(n,y)$ is fixed and
$\pr(z=0)=\exp(-\eta\sum_iu_i\kappa_i)\to1$.  Hence
$1-\alpha\le\pr(z\ne0)+\sum_{n,y}\pr(n,y)\mathbf 1\{c/\eta\le\sbar(n,y,0)\}$; the indicator decreases to
$\mathbf 1\{\sbar(n,y,0)=\infty\}$, and dominated convergence gives the claim for $c>0$.  For $c=0$, let $c\downarrow0$ at
fixed $\kappa_i$: the probability of the event $\{\sbar(n,y,0)=\infty\}$ is continuous in the Poisson means, and
the event does not depend on $c$.
\end{proof}

\emph{Fixed number of channels.}  With $N$ fixed and the counts growing, $s=ks_0$, $b_i=kb_{i0}$ and $u_i=ku_{i0}$ with $\varepsilon_i$ and $t_i$ fixed, the
argument of Theorem~\ref{thm:cost} applied channel by channel gives, in outline, the same factor, $\kappa_N$ with $u_i$
and $b_i$ replaced by $u_{i0}$ and $b_{i0}$.  There restricting each channel's maximum to \eqref{eq:Rg}, with $\gamma$
divided between the channels, again loses nothing to first order.

\section{Choice of statistic and the remaining over-coverage}\label{S:choice}
\begin{table}[!htb]
\centering\small
\caption{Median ratio of the $90\%$ and $99\%$ limits to the Dempster--Shafer limit, and coverage of the
$90\%$ plausibility region; ten channels, challenge truth, 3000 data sets for coverage and the first 300
for limits, the same in every row.  Limits by bisection; Table~\ref{tab:ten} uses interval-checked limits.  These runs used the signal levels 3, 10 and
25 only, and the generator draws each level in turn, so their data sets differ from those of
Table~\ref{tab:ten}.  For the linear statistic with $\eta=0.2$ on the data sets of Table~\ref{tab:ten}, interval-checked limits exceeded
bisection limits by at most $0.05$ at $90\%$ and $0.2$ at $99\%$ (Appendix~\ref{S:num}); the rows of this table use other data sets
and statistics and were not checked in this way.  Bootstrap standard errors are at most $0.012$ for the median ratios at $90\%$ and $0.008$ at $99\%$, and the binomial standard error of coverage is at most $0.006$}\label{tab:stat}
\begin{tabular}{l ccc ccc ccc}
\toprule
& \multicolumn{3}{c}{ratio $90\%$, $s=$} & \multicolumn{3}{c}{ratio $99\%$, $s=$} & \multicolumn{3}{c}{coverage $90\%$, $s=$}\\
statistic & 3 & 10 & 25 & 3 & 10 & 25 & 3 & 10 & 25\\
\midrule
normal scores & 0.972 & 1.014 & 1.003 & 0.983 & 1.009 & 1.000 & 0.927 & 0.929 & 0.932\\
linear, $\eta=0$ & 0.971 & 0.996 & 0.995 & 0.978 & 0.993 & 0.992 & 0.937 & 0.929 & 0.926\\
linear, $\eta=0.05$ & 0.957 & 0.995 & 0.994 & 0.966 & 0.991 & 0.991 & 0.918 & 0.926 & 0.926\\
linear, $\eta=0.1$ & 0.941 & 0.992 & 0.993 & 0.959 & 0.990 & 0.991 & 0.909 & 0.921 & 0.924\\
linear, $\eta=0.2$ & 0.925 & 0.987 & 0.994 & 0.947 & 0.990 & 0.992 & 0.904 & 0.914 & 0.923\\
linear, $\eta=0.35$ & 0.914 & 0.992 & 0.997 & 0.943 & 0.996 & 0.998 & 0.903 & 0.913 & 0.922\\
linear, $\eta=0.5$ & 0.909 & 0.996 & 1.000 & 0.948 & 1.005 & 1.005 & 0.900 & 0.914 & 0.921\\
\bottomrule
\end{tabular}
\end{table}

Table~\ref{tab:stat} compares the linear statistic with weight spreads $\eta$ in $w_i=1+\eta\phi_i$ and a
normal-score combination $\sum_i\{w_{s,i}\Phi^{-1}(G_{s,i})+w_{b,i}\Phi^{-1}(G_{b,i})\}$ of the two layers'
mid-distribution functions, with $w_{s,i}=\{T_{s,i}\theta_i(1-\theta_i)\}^{1/2}$,
$w_{b,i}=(1-\theta_i)\{T_{b,i}p_i(1-p_i)\}^{1/2}/(1-p_i)$, $\theta_i=s/(s+u_i)$ and $p_i=1/(1+t_i)$.  Here
$G_{s,i}=F_{s,i}(z_i-1)+f_{s,i}(z_i)/2$, with $F_{s,i}$ and $f_{s,i}$ the distribution and mass functions of
$\Bin(T_{s,i},1-\theta_i)$, the conditional law of $z_i$, and $G_{b,i}$ is defined in the same way for $y_i$ under
$\Bin(T_{b,i},1-p_i)$.  The $p$-value is the conditional probability that the combination is at least its observed
value; a common positive factor, such as a normalization, does not change this event.

With $\eta=0.2$ the choice of $\phi$ matters little.  Over five independent draws of $\phi$ from the
uniform distribution on $[-1,1]^{10}$ at the challenge truth, the median ratio of the $90\%$ limit to the
Dempster--Shafer limit ranged over $0.918$--$0.937$, $0.984$--$0.986$ and $0.991$--$1.000$ at $s=3,10,25$,
against $0.925$, $0.987$ and $0.994$ for the fixed $\phi$ of the paper, and coverage over $0.902$--$0.907$,
$0.912$--$0.917$ and $0.920$--$0.923$.  At the heterogeneous truth three draws gave $0.904$--$0.922$,
$0.973$--$0.977$ and $0.982$--$0.985$.

To locate the over-coverage, the latent counts were simulated as well, so that the $p$-value at the
true latent value could be computed; 2000 data sets per $s$, grid of $2^{12}$ points:
\begin{center}\small
\begin{tabular}{l cccccc}
coverage $90\%$, $s=$ & 1 & 3 & 5 & 10 & 15 & 25\\

normal scores, at the true latent value & 0.909 & 0.926 & 0.911 & 0.916 & 0.902 & 0.901\\
normal scores, recursion bound on the maximum & 0.919 & 0.937 & 0.931 & 0.931 & 0.926 & 0.925\\
linear, $\eta=0$, at the true latent value & 0.934 & 0.944 & 0.933 & 0.925 & 0.909 & 0.907\\
linear, $\eta=0$, recursion bound on the maximum & 0.935 & 0.944 & 0.934 & 0.935 & 0.923 & 0.920\\
\end{tabular}
\end{center}
For the linear statistic the recursion bound on the maximum costs at most $0.015$ ($0.0145$ at $s=15$), in
line with Proposition~\ref{prop:resid},
while with equal weights its lattice makes it conservative even at the true latent value; the weights
remove most of the latter.  On data sets with at most 4096 compatible vectors, where the exact maximum
could be enumerated, the channel-by-channel recursion exceeded it by a median of at most $0.004$ in
$\pl$ for the normal scores; for the linear statistic by less than $0.002$ at $s\le5$ and $s=25$ and by
$0.017$ and $0.018$ at $s=10$ and $15$.  The enumerable data sets are fewer at larger $s$: 1535 of 2000 at
$s=10$, 660 at $s=15$ and 17 at $s=25$, so the value at $s=25$ is imprecise.

The tie-breaking
vector is
\[
\phi=(0.7071,\,-0.4142,\,0.1623,\,-0.8730,\,0.5826,\,-0.2361,\,0.9282,\,-0.6458,\,0.3166,\,-0.0541),
\]
with its first two entries used for two channels, and $w_i=1+0.2\phi_i$.

\section{Further results for ten channels}\label{S:ten}
These results complete \S\ref{sec:sim-banff} and use the data sets of Table~\ref{tab:ten}.

\emph{The known-nuisance bound.}  At $s=0$ the median latent limits, $2.99$ at $90\%$ and $6.58$ at $99\%$, are within
$4\%$ and $7\%$ of the medians of the uniformly most accurate randomized limit for known $b_i$ and $\varepsilon_i$.
At $90\%$ the $75\%$ and $90\%$ quantiles of the latent limit, $4.78$ and $6.64$, are $5\%$ and $9\%$ above those of
the bound.

\emph{Regions at $s=0$.}  At $s=0$ the $90\%$ region was empty in $9.2\%$ of these data sets, and these count as zero
in the medians.  In a further $0.3\%$ it excluded $s=0$ without being empty, with limits $0.07$ to $0.23$, because
$\pl_x$ is not monotone near zero.  It was never empty at $99\%$.  The randomized known-nuisance confidence region
excludes $s=0$ with probability exactly $0.1$; reported as $[0,U]$ with $U\ge0$ it always contains $0$, and these
cases count as zero in its medians.

\emph{The $r^*/r$ limits.}  At $s=3$ the $99\%$ limit covered $0.980$.  On the data sets in which $r^*$ could be
computed at the true $s$, $r^*$ covered $1.00$ at the challenge truth and $s=1$, against $0.42$ for $r$ on the rest.
This does not show that $r^*$ alone would be valid, and changing the numerical rules of the implementation left the
coverage at $s=1$ unchanged (Appendix~\ref{S:rstar}).  Over the signal levels, $r^*$ was computed for $57$ to $97\%$ of data
sets at the challenge truth and for $17$ to $43\%$ at the heterogeneous truth, where five channels have small
calibration counts.  At $s\le1$ the $r^*/r$ median was longer than the latent one.

\emph{Choice of statistic.}  Simulations of the latent counts show that the conservativeness of the equal-weight
procedure, coverage $0.937$ at $s=3$, is already present at the true latent value, where the coverage was $0.944$,
and that the maximum together with its recursion bound added at most $0.015$ at any $s$ (Appendix~\ref{S:choice}).  A
normal-score combination of the two layers, and a randomized version of it, gave longer limits.

\emph{Supremum-based constructions and two channels.}  With ten channels the supremum-based constructions we could
compute, which combine or bound per-channel suprema, had median limits $11$ to $109\%$ longer than the
Dempster--Shafer medians for $0\le s\le25$ (Appendix~\ref{S:sup}).  With two channels the median ratio to Dempster--Shafer
is $0.68$ to $0.85$ at $90\%$ (Appendix~\ref{S:two}).  In the nuisance scans the lowest cells, rerun with $20{,}000$ data sets,
covered $0.909$ to $0.918$ (Appendix~\ref{S:scan}).

\section{Two channels}\label{S:two}
\begin{table}[!htb]
\centering\small
\caption{Two channels, the first two of the challenge ($t=15,17$; $u=50,55$), at the challenge truth and with one nearly dead channel.  Columns as in Table~\ref{tab:ten}: coverage of the reported upper intervals on all 3000 data sets per row, which for L
equalled the frequency with which the region contained the true $s$ in every row, and limits on the first 300.  Bootstrap standard errors are at most $3.1$ for the median limits and $0.011$ for the median ratios}\label{tab:two}
\setlength{\tabcolsep}{4.5pt}
\begin{tabular}{r ccc ccc cc c}
\toprule
& \multicolumn{3}{c}{coverage $90\%$} & \multicolumn{3}{c}{median $90\%$ limit} & \multicolumn{2}{c}{ratio} & coverage\\
$s$ & L & DS & A & L & DS & A & $90\%$ & $99\%$ & $99\%$, L\\
\midrule
\multicolumn{10}{l}{\emph{$b_i=0.3$, $\varepsilon_i=0.1$}}\\
0 & 1.000 & 1.000 & 1.000 & 14.2 & 20.2 & 7.7 & 0.68 & 0.75 & 1.000\\
5 & 0.996 & 1.000 & 0.860 & 20.2 & 25.6 & 16.1 & 0.77 & 0.79 & 1.000\\
10 & 0.943 & 0.989 & 0.870 & 25.9 & 33.4 & 22.6 & 0.80 & 0.80 & 1.000\\
25 & 0.923 & 0.960 & 0.888 & 54.3 & 66.9 & 51.7 & 0.83 & 0.82 & 0.995\\
50 & 0.911 & 0.946 & 0.889 & 93.2 & 109.1 & 88.1 & 0.84 & 0.83 & 0.990\\
\midrule
\multicolumn{10}{l}{\emph{$b_i=0.3$, $\varepsilon=(0.2,0.02)$}}\\
0 & 1.000 & 1.000 & 1.000 & 11.4 & 16.8 & 5.4 & 0.68 & 0.76 & 1.000\\
5 & 0.995 & 1.000 & 0.825 & 18.7 & 23.8 & 14.8 & 0.79 & 0.81 & 1.000\\
10 & 0.941 & 0.983 & 0.856 & 26.9 & 33.0 & 22.6 & 0.81 & 0.81 & 1.000\\
25 & 0.928 & 0.959 & 0.902 & 49.9 & 58.6 & 46.2 & 0.84 & 0.84 & 0.995\\
50 & 0.911 & 0.951 & 0.896 & 90.7 & 108.2 & 88.2 & 0.85 & 0.83 & 0.991\\
\bottomrule
\end{tabular}
\end{table}
Table~\ref{tab:two} gives two channels, the first two of the challenge, at the challenge truth and with
one nearly dead channel, $\varepsilon=(0.2,0.02)$.  The median ratio to Dempster--Shafer is $0.68$ to $0.85$ at
$90\%$, and the latent limit is the shorter one on more than $99\%$ of data sets.  The gain is larger than
with ten channels because here the Dempster--Shafer limits over-cover at every $s$, with coverage $0.95$
to $1$, whereas the latent coverage is $0.91$ to $0.94$ for $s\ge10$.  With two channels the supremum over
all nuisance parameters can still be computed, as described in Appendix~\ref{S:sup}.  At the challenge truth its
median $90\%$ limits are $22.3$, $30.1$, $55.8$ and $96.2$ at $s=5$, $10$, $25$ and $50$, against $20.2$, $25.9$,
$54.3$ and $93.2$ for the latent method on the data sets of Table~\ref{tab:two}, which differ from those used for the
supremum.

\section{Supremum-based constructions}\label{S:sup}
Given the channel total $M_i=n_i+y_i+z_i$, channel $i$ is trinomial with probabilities proportional to
$(1+\rho_is,\,t_i,\,u_i\rho_i)$, $\rho_i=\varepsilon_i/b_i$.  In the parametrization $(s,\rho_i,\mu_i)$, with
$\mu_i=\varepsilon_is+b_i+t_ib_i+u_i\varepsilon_i$ the mean of $M_i$, the law of $M_i$ depends only on $\mu_i$, which varies freely for
fixed $(s,\rho_i)$, and the conditional law given $M_i$ depends only on $(s,\rho_i)$; in this sense $M_i$ is
S-ancillary for $(s,\rho_i)$.  It is not ancillary for $s$ with $b_i$ and $\varepsilon_i$ held fixed.  Calibrating the
constrained profile signed root $r^+$ by $\sup_{\rho}\pr_{s,\rho}\{r^+(X;s)\le r^+(x;s)\mid M\}$ is exact for every
nuisance value.  Computed over a finite grid of values of $\rho$, it is a discretized supremum, a lower
approximation to the exact one, so its validity is not guaranteed; its coverage is evaluated below and in
Table~\ref{tab:task1b} at the nuisance values examined.

\emph{One channel.}  The exact coverage of this construction on the task-1b design, with a grid of 4001
values of $\rho$, is in Table~\ref{tab:task1b}.

\emph{Two channels.}  The supremum over $(\rho_1,\rho_2)$ of the joint profile signed root's conditional
distribution function, computed over a grid, is a bilinear form in the two trinomial probability vectors.  We enumerated all
data pairs with $M_1,M_2\le40$ for 82 nuisance values and 14 signal levels, 1148 combinations, counting
the probability outside this range as non-coverage.  In the 824 combinations where that probability is
below $10^{-4}$, no coverage was below nominal: the minimum exact coverage was $0.908$ at $90\%$ and $0.9916$
at $99\%$, against $0.941$ and $0.9953$ for Dempster--Shafer.  In the other combinations, mostly large $s$
with $\varepsilon_i=0.2$, the enumerated range holds too little of the probability to be informative.  The grid of 15 values of each $\log_{10}\rho_i$ per unit over $\pm3$ around $\log_{10}(1/3)$, with $\rho_i=0$ and $\infty$,
was checked against 40 per unit over $\pm5$ on 48{,}000 and 36{,}000 simulated data sets at the two truths, over 12 signal
levels: the plausibility rose by at most $0.0008$, and the $90\%$ coverage decision changed for 2 and 1 of them.

\emph{Ten channels.}  The supremum over ten nuisance ratios is not computable directly.
Table~\ref{tab:S5} gives the median $90\%$ limits of the supremum-based constructions we tried, at every signal
level studied.  The envelope convolves the per-channel null distributions of the signed roots, each
maximized over its channel's $\rho_i$; the Stouffer construction combines per-channel plausibilities.  The
two likelihood-ratio constructions use $\sum_i\{l_i(s)-l_i(s/2)\}$, with $l_i$ the profile log-likelihood of
channel $i$, and bound the joint supremum by a channel-by-channel recursion, over all $\rho_i$ or over
per-channel Clopper--Pearson sets for $\rho_i$ at level $1-\gamma/10$ with $\gamma=10^{-3}$, adding $\gamma$
\citep{BergerBoos1994}.  Apart from the discretization of each $\rho_i$, all are exact; the median ratios to Dempster--Shafer range
from $1.11$ to $2.09$.
\begin{table}[!htb]
\centering\small
\caption{Ten channels, challenge truth: median $90\%$ limits of supremum-based constructions and the
Dempster--Shafer medians on the same data sets, with their ratio.  Envelope and Stouffer: 5000 data sets
per $s$; likelihood ratio: the first 200 of them.  Bootstrap standard errors are at most $0.18$ for the medians over 5000 data sets and $0.99$ for those over 200}\label{tab:S5}
\setlength{\tabcolsep}{4pt}
\begin{tabular}{r ccc c ccc c ccc}
\toprule
& \multicolumn{3}{c}{median limit, 5000 data sets} && \multicolumn{3}{c}{median limit, 200 data sets} && \multicolumn{3}{c}{ratio to Dempster--Shafer}\\
$s$ & envelope & Stouffer & DS && LR, all $\rho$ & LR, sets & DS && envelope & Stouffer & LR, sets\\
\midrule
0 & 6.92 & 9.25 & 4.43 && 5.93 & 5.19 & 4.23 && 1.56 & 2.09 & 1.23\\
0.5 & 8.01 & 9.78 & 4.92 && 6.95 & 6.14 & 4.87 && 1.63 & 1.99 & 1.26\\
1 & 8.90 & 10.29 & 5.40 && 7.71 & 6.95 & 5.69 && 1.65 & 1.91 & 1.22\\
2 & 10.84 & 11.66 & 6.56 && 8.45 & 7.72 & 6.38 && 1.65 & 1.78 & 1.21\\
3 & 12.63 & 13.23 & 7.75 && 9.65 & 8.87 & 7.38 && 1.63 & 1.71 & 1.20\\
5 & 15.85 & 16.66 & 10.13 && 13.05 & 12.20 & 10.63 && 1.57 & 1.65 & 1.15\\
7.5 & 19.98 & 20.98 & 13.41 && 16.30 & 15.17 & 13.52 && 1.49 & 1.57 & 1.12\\
10 & 23.80 & 24.55 & 16.50 && 18.90 & 17.79 & 15.85 && 1.44 & 1.49 & 1.12\\
15 & 31.31 & 31.86 & 22.53 && 26.54 & 25.10 & 22.55 && 1.39 & 1.42 & 1.11\\
20 & 38.49 & 38.88 & 28.76 && 33.85 & 32.44 & 28.82 && 1.34 & 1.35 & 1.13\\
25 & 45.92 & 46.26 & 34.99 && 41.38 & 39.33 & 35.06 && 1.31 & 1.32 & 1.12\\
\bottomrule
\end{tabular}
\end{table}
A diagnostic on the first 60 of these data sets at $s=10$, $15$ and $25$ separates the cost of the supremum
from the cost of computing it.  Replacing the per-channel sets by a joint confidence set for
$(\rho_1,\dots,\rho_{10})$, obtained by combining the per-channel binomial $p$-values of $z_i$ given $y_i+z_i$ by
Fisher's method, gave median limits $18.38$, $22.54$ and $38.74$, against $18.76$, $23.01$ and $39.81$ with
per-channel sets and $16.49$, $20.49$ and $35.34$ for Dempster--Shafer on the same data sets.  A search over
that joint set gave lower bounds on the exact restricted supremum of $16.45$, $20.74$ and $36.01$, and the
same statistic calibrated at the true nuisance values, which is not a procedure, gave $15.77$, $19.87$ and
$33.95$.  At $s=25$ the supremum over the ten-dimensional nuisance therefore costs at least $6\%$ before any
slack from computing it.

\section{A randomized latent construction and its de-randomization}\label{S:ran}
Replacing each layer's mid-distribution function by a randomized probability integral transform,
$V=F(k-1)+Uf(k)$ with independent uniforms, makes the standardized normal-score combination
$h$ exactly standard normal at the true latent value, and $1-\Phi(\min h)$ over the compatible values
is an exactly valid plausibility under the joint law of the data and the uniforms.  Its limits depend on
$2N$ auxiliary uniforms; on the first row of the task-2 file the $90\%$ limit ranged from $6.5$ to $15.7$ over
32 randomizer values.  Table~\ref{tab:S6} compares four summaries over the uniforms, whose guarantees
differ.  The pivot is non-decreasing in every uniform, so the supremum over the randomizers is attained
as all of them tend to zero.  It dominates every draw, so it is deterministic and exactly valid.  The other
three use $M$ points of a scrambled Sobol' sequence, drawn once for all data sets: the maximum of the $M$
contours, and twice their mean or their median, each clipped at one, the median of 32 values being the
average of the 16th and 17th smallest.  Each point is marginally uniform, so the maximum dominates a valid single draw, and
the two merging rules are valid for arbitrarily dependent $p$-values \citep{VovkWang2020}.  All three are
therefore valid under the joint law of the data and the points, but they depend on the points, so they
remain randomized procedures.  With the points held fixed, no general validity follows.  If $p(X,U)=U$, the
maximum over fixed points $u_1,\dots,u_M$ is the constant $c=\max_ju_j<1$, and $\pr(c\le\alpha)=1$ at $\alpha=c$.
\begin{table}[!htb]
\centering\small
\caption{Median $90\%$ limit of summaries of the randomized construction over its uniforms, divided by that of
a single draw; challenge truth.  Only the supremum over the randomizers is deterministic}\label{tab:S6}
\begin{tabular}{l cccc c cccc}
\toprule
& \multicolumn{4}{c}{ten channels, $s=$} & & \multicolumn{4}{c}{two channels, $s=$}\\
& 5 & 10 & 15 & 25 & & 5 & 10 & 25 & 50\\
\midrule
supremum over randomizers & 2.22 & 1.85 & 1.58 & 1.44 & & 1.95 & 1.63 & 1.44 & 1.32\\
maximum over 8 points & 1.43 & 1.18 & 1.03 & 1.08 & & 1.55 & 1.37 & 1.20 & 1.08\\
maximum over 32 points & 1.43 & 1.33 & 1.14 & 1.09 & & 1.55 & 1.37 & 1.22 & 1.26\\
twice the mean of 32 & 1.17 & 1.16 & 1.09 & 1.08 & & 1.43 & 1.31 & 1.22 & 1.21\\
twice the median of 32 & 1.12 & 1.13 & 1.09 & 1.07 & & 1.33 & 1.30 & 1.21 & 1.20\\
\bottomrule
\end{tabular}
\end{table}
The deterministic construction of the paper needs no randomizers and does not use these devices; with
ten channels it was shorter than a single randomized draw at every signal level (median ratio $0.67$ to
$0.98$), and with two channels the two were within $5\%$.

\section{Implementation of the $r^*/r$ limits}\label{S:rstar}
The limits follow \citet[\S3]{DavisonSartori2008}: $r$ is the signed root of the profile likelihood ratio, the
sample-space direction is $\varphi(\theta)=V^{\mathrm T}\log\mu(\theta)$ with $V=\partial\mu/\partial\theta^{\mathrm T}$ at the maximum
likelihood estimate, $r^*=r+r^{-1}\log(q/r)$, and the upper limit solves $\Phi\{r^*(s)\}=\alpha$, truncated at zero.
The signal estimate is computed over $s\ge-50$ subject to positive means, so it may be negative.  Each
channel's constrained fit at fixed $s$ is computed through the trinomial law given $M_i$, by golden-section
search over $\log\rho_i$ on $[-30,30]$.  The likelihood root $r$ replaces $r^*$ when a constrained fit lies on the
boundary of this range, which happens when some counts are zero, or when a fitted $\log\rho_i$ exceeds $12$ in
absolute value; without the second rule, numerically singular information matrices gave corrections
$|r^*-r|$ up to $46$.  The implementation reproduces the one- and ten-channel examples of
\citet{DavisonSartori2008} to the printed precision.

The table splits the coverage of the $90\%$ limits on the data sets of Table~\ref{tab:ten} by whether $r^*$ could
be computed at the true $s$; the coverage event is $\Phi\{r^*(s)\}>\alpha$, or the same with $r$, evaluated at the true
$s$.  Since the fallback can change with $s$, this need not coincide with the rule applied during inversion; on
these data sets, however, coverage of the computed $r^*/r$ limits, now in Table~\ref{tab:ten}, agreed with it to
three decimals in every row.
\begin{center}\small
\begin{tabular}{l cccccc c cccccc}
& \multicolumn{6}{c}{challenge truth, $s=$} && \multicolumn{6}{c}{heterogeneous truth, $s=$}\\
& 1 & 3 & 5 & 10 & 15 & 25 && 1 & 3 & 5 & 10 & 15 & 25\\

fraction with $r^*$ & 0.73 & 0.88 & 0.94 & 0.96 & 0.97 & 0.97 && 0.28 & 0.32 & 0.35 & 0.36 & 0.35 & 0.43\\
coverage, $r^*$ used & 1.00 & 0.99 & 0.93 & 0.91 & 0.91 & 0.89 && 1.00 & 0.96 & 0.92 & 0.90 & 0.90 & 0.91\\
coverage, $r$ used & 0.42 & 0.31 & 0.58 & 0.92 & 0.88 & 0.94 && 0.76 & 0.84 & 0.89 & 0.89 & 0.88 & 0.87\\
coverage, all & 0.84 & 0.91 & 0.91 & 0.91 & 0.91 & 0.89 && 0.83 & 0.88 & 0.90 & 0.89 & 0.89 & 0.89\\
\end{tabular}
\end{center}
At small $s$ the undercoverage comes from the data sets in which $r$ is used, which are those with small
counts.  Coverage of $r^*$ among the remaining data sets is a conditional quantity and does not show that $r^*$
alone would be valid.  On the task-1b box, where the split refers to the inverted limits, a point counting as
an $r$ point when its $r^*/r$ and $r$ limits coincide, the same holds at the nuisance value and signal level of
lowest $90\%$ coverage for each $\varepsilon$: points at which $r$ was used carry $0.143$ of the non-coverage against $0.007$
for $r^*$ at $\varepsilon=0.1$, and all but at most $0.0001$ of it at $\varepsilon=0.3$, $1$ and $2$.

The numerical rules of the implementation were varied on the same data sets.  With the default rules,
at the challenge truth and $s=1$, $24\%$ of data sets fell back to $r$ because a constrained fit lay on the edge of
the search range, which happens with zero counts, and $3\%$ because of the guard; at the heterogeneous truth
the figures were $23\%$ and $49\%$, and the guard caused most fallbacks at every $s$.  A guard of $8$ or $16$ in place
of $12$, the range $[-40,40]$ for $\log\rho_i$ and the lower bound $-200$ for the signal estimate gave the same fractions
and coverage within $0.001$.  Removing the guard changed the results as follows.
\begin{center}\small
\begin{tabular}{l ccc c ccc}
& \multicolumn{3}{c}{challenge truth, $s=$} && \multicolumn{3}{c}{heterogeneous truth, $s=$}\\
& 1 & 3 & 10 && 1 & 3 & 10\\

fraction with $r^*$, guard $12$ & 0.727 & 0.879 & 0.961 && 0.276 & 0.324 & 0.363\\
fraction with $r^*$, no guard & 0.759 & 0.914 & 0.998 && 0.766 & 0.839 & 0.995\\
coverage $90\%$, guard $12$ & 0.842 & 0.908 & 0.906 && 0.830 & 0.882 & 0.891\\
coverage $90\%$, no guard & 0.840 & 0.909 & 0.905 && 0.831 & 0.906 & 0.891\\
\end{tabular}
\end{center}
Without the guard the correction is computed from the nearly singular information matrices described
above.  The undercoverage at $s=1$ is the same either way, so it does not come from the guard.

\section{Normalized contours as projected random sets}\label{S:im}
For fixed $s$ and latent value $\tau$, let $F_{s,\tau}$ be the distribution function of $S_{s,\tau}(X)$ under $Q_{s,\tau}$.  The
association
\[
F_{s,\tau}\{S_{s,\tau}(X)-\}\le U<F_{s,\tau}\{S_{s,\tau}(X)\},\qquad U\sim\mathrm{Unif}(0,1),
\]
is a generalized association in the sense of \citet{Martin2018}; the left limit matters because the law is
discrete.  Predict $U$ by the random set $[0,W]$, $W\sim\mathrm{Unif}(0,1)$, which is valid because $\pr(W\ge u)=1-u$.  For
observed $x$ the values of $U$ consistent with $x$ form an interval $I_{s,\tau}(x)$ of positive length when $\tau\in C_s(x)$,
and $\pr\{[0,W]\cap I_{s,\tau}(x)\ne\emptyset\}=1-F_{s,\tau}\{S_{s,\tau}(x)-\}=p_{s,\tau}(x)$.  Using the same $W$ for every compatible
latent value and projecting out $\tau$ gives
\[
\Gamma_x(W)=\{s\ge0:[0,W]\cap I_{s,\tau}(x)\ne\emptyset\ \text{for some}\ \tau\in C_s(x)\}=\{s\ge0:\pl_x(s)\ge1-W\},
\]
so $\pr\{s\in\Gamma_x(W)\}=\pl_x(s)$: the contour \eqref{eq:pl} is that of this projected random set, and no
distribution is placed on the latent value.  Independent draws for different latent values would not give
the maximum.

Suppose that $m_x=\max_{s\ge0}\pl_x(s)$ is attained, with maximizer set $M_x$.  Then $\Gamma_x(W)$ is nonempty exactly when
$W\ge1-m_x$, which has probability $m_x$.  Conditioning on a nonempty image gives
$\pr\{s\in\Gamma_x(W)\mid\Gamma_x(W)\ne\emptyset\}=\pl_x(s)/m_x$, the rescaled contour.  Enlarging the predictive set only until the
image becomes nonempty, $[0,\max(W,1-m_x)]$, as in the elastic belief method of \citet{ErminiLeafLiu2012}, leaves
every nonempty image unchanged and maps every conflicting draw to $\Gamma_x(1-m_x)=M_x$, so that
$\pr\{s\in\Gamma_x(\max(W,1-m_x))\}$ is the completed contour $\pl^E_x(s)$ of Proposition~\ref{prop:complete}.  The stretching is
applied to the projected image; stretching separately for each latent value is a different procedure.  In
the zero-count example of \S\ref{sec:empty} the conflict probability $1-m_x=15/16$ is discarded by conditioning
and transferred to $\{0\}$ by stretching: the belief in $\{0\}$ is $0$ after rescaling and $15/16$ after elastic
completion, while the plausibility of $\{0\}$ is one in both cases and the $90\%$ regions are $[0,2.59)$ and $\{0\}$.
The argument concerns the exact contour \eqref{eq:pl}; the computed upper bounds of \S\ref{sec:computation} are not of this
form.

\section{Probability limits of the profile estimator}\label{S:profile}
With $N$ identical channels at $s_0=5$, $b=0.3$ and $\varepsilon=0.1$, the profile maximum likelihood estimator of $s$
converges, as $N\to\infty$, under standard conditions for M-estimators, to the maximizer of the expected
per-channel profile log-likelihood
$\bar l(s)=E_{s_0,b,\varepsilon}\{l_p(s;n,y,z)\}$, where $l_p$ maximizes the channel's log-likelihood over $(b,\varepsilon)$ at fixed
$s$; the Poisson factor of the total $n+y+z$ does not involve $s$ after profiling, so we use the trinomial profile
of Appendix~\ref{S:rstar}.  The expectation is a sum over the counts, truncated where the joint Poisson probability is
below $10^{-14}$; the retained mass is at least $1-10^{-11}$ in every design.  We evaluated $\bar l$ on a grid of step
$0.05$ over $[-2,40]$.  It has a single local maximum at $(t,u)=(15,50)$, $(33,95)$ and $(3.3,10)$, at $5.00$, $5.00$ and
$5.05$; two at $(1,10)$, at $0$ and $3.40$, the second being the global one; and one at the boundary $s=0$ at
$(1,100)$.  Refining the grid near each maximum gives $4.979$, $4.995$, $5.049$, $3.411$ and $0$.  These are numerical
estimates of the maximizers.  As checks, truncating the support at $10^{-20}$ instead of $10^{-14}$ over a wider range
gave the same values, and on a grid of step $5$ over $[15,100]$ the criterion stayed below its maximum.  A small
omitted probability does not by itself bound the omitted part of the expectation of an unbounded
log-likelihood, so these checks support the values without proving them.

\section{The archived challenge files}\label{S:files}
The challenge data were taken from the challenge web page \citep{Heinrich2006},
\url{http://newton.hep.upenn.edu/~heinrich/birs/}, through its 2009 snapshot in the Internet Archive.
\citet{Heinrich2008} evaluated coverage at $b=3$, $\varepsilon=1$ for the single-channel tasks~1a and~1b and at
$\varepsilon_i=0.1$, with $b_i$ near $0.3$, for the ten-channel task~2.  The files agree.  In the task-2 file the
channel means of $y_i/t_i$ lie between $0.2998$ and $0.3008$ and those of $z_i/u_i$ between $0.0998$ and
$0.1003$, with $t_i=13+2i$ and $u_i=45+5i$, and in the task-1a file the means of $y/t$ and $z/u$ are $3.01$ and
$1.007$.  \citet[\S2.2]{Edlefsen2009} state the values for tasks~1b and~2 the other way round, $\varepsilon=0.1$
and $b=0.3$ for task~1b, and give $t_i=15+2i$ and $u_i=53+2i$ for task~2.  Their report that the
Dempster--Shafer coverage on task~1b is close to $95\%$ and $99.5\%$ agrees with the exact coverage at
$b=3$, $\varepsilon=1$ from the box of \S\ref{sec:task1}, $0.949$ to $0.968$ and $0.996$ to $0.999$ for $5\le s\le25$.

{\sloppy The first data set of task~2, analysed in \S\ref{sec:data-files}, has $n=(1,1,0,3,0,0,0,2,1,1)$,
$y=(7,2,5,7,8,7,15,8,10,6)$ and $z=(8,2,7,9,5,6,5,9,15,7)$.\par}

\section{Nuisance scans}\label{S:scan}
\begin{figure}[!htb]
\centering\includegraphics[width=\textwidth]{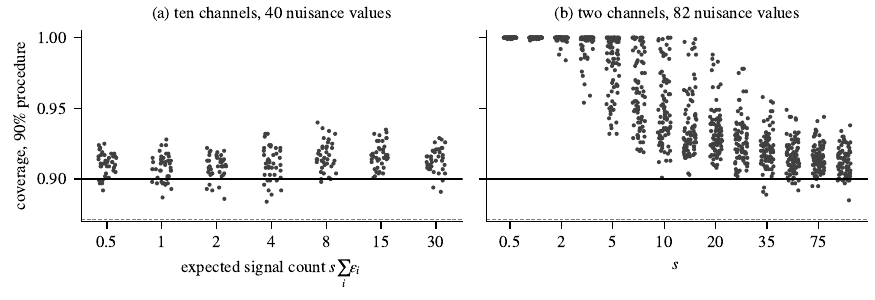}
\caption{Estimated coverage of the $90\%$ latent procedure, 1000 data sets per cell, jittered
horizontally.  (a) Ten channels with the task-2 constants, 40 random nuisance values at seven signal
levels; (b) two channels, 82 nuisance values at 14 signal levels.  Solid line, nominal level; broken line,
three standard errors below it.}\label{fig:S1}
\end{figure}
Figure~\ref{fig:S1} shows the estimated coverage in every cell.
Coverage of the $90\%$ and $99\%$ plausibility regions was estimated from 1000 data sets per cell over
(i) 82 two-channel nuisance values ($b_i\in\{0.1,0.3,0.6\}$, $\varepsilon_i\in\{0.03,0.1,0.2\}$ independently, plus
$\varepsilon=(0.2,0.02)$) at 14 signal levels from $0.5$ to $100$, and (ii) 40 random ten-channel values,
$b_i\sim U(0.05,1)$, $\log\varepsilon_i\sim U(\log0.01,\log0.3)$, at the seven signal levels at which
$s\sum_i\varepsilon_i\in\{0.5,1,2,4,8,15,30\}$.
\begin{center}\small
\begin{tabular}{l cc cc c}
& \multicolumn{2}{c}{coverage $90\%$} & \multicolumn{2}{c}{coverage $99\%$} & cells more than three\\
& minimum & median & minimum & median & standard errors below\\

two channels, 1148 cells & 0.885 & 0.942 & 0.983 & 1.000 & 0\\
ten channels, 280 cells & 0.884 & 0.913 & 0.982 & 0.992 & 0\\
\end{tabular}
\end{center}
The three lowest cells of each design at each level were rerun with 20{,}000 data sets (standard
errors $0.002$ at $90\%$ and $0.0007$ at $99\%$).  Ten channels: $0.909$, $0.911$ and $0.910$ at $90\%$, and
$0.992$, $0.992$ and $0.993$ at $99\%$.  Two channels: $0.918$, $0.910$ and $0.917$ at $90\%$, and $0.992$,
$0.991$ and $0.993$ at $99\%$.  The low values in the scan are consistent with Monte Carlo variation.

\section{The on/off problem: additional results}\label{S:onoff}
\begin{table}[!htb]
\centering\footnotesize
\caption{On/off problem with $t=1$: exact coverage and medians of the $90\%$ limits, and coverage and medians of the latent and supremum $99\%$ limits.  Labels as in Table~\ref{tab:onoff}}\label{tab:S7}
\setlength{\tabcolsep}{4pt}
\begin{tabular}{rr ccc cccc ccc}
\toprule
& & \multicolumn{3}{c}{coverage $90\%$} & \multicolumn{4}{c}{median $90\%$ limit} & cov.\ $99\%$ & \multicolumn{2}{c}{median $99\%$}\\
$b$ & $s$ & L & S & A & L & S & A & O & L & L & S\\
\midrule
0.5 & 0 & 1.000 & 1.000 & 1.000 & 2.30 & 2.35 & 0.85 & 1.61 & 1.0000 & 4.61 & 4.65\\
0.5 & 1 & 0.979 & 1.000 & 0.777 & 4.38 & 3.90 & 2.90 & 3.20 & 1.0000 & 7.55 & 6.65\\
0.5 & 3 & 0.960 & 0.926 & 0.847 & 7.59 & 6.70 & 5.80 & 6.00 & 0.9996 & 11.78 & 10.05\\
0.5 & 5 & 0.966 & 0.939 & 0.899 & 10.46 & 9.30 & 8.45 & 8.60 & 0.9956 & 15.39 & 13.15\\
0.5 & 10 & 0.963 & 0.922 & 0.890 & 17.10 & 15.45 & 14.65 & 14.73 & 0.9977 & 23.38 & 20.15\\
\addlinespace
2 & 0 & 1.000 & 1.000 & 1.000 & 4.10 & 3.90 & 2.80 & 2.50 & 1.0000 & 7.55 & 6.65\\
2 & 1 & 0.944 & 1.000 & 0.950 & 5.63 & 4.55 & 4.20 & 3.88 & 0.9990 & 9.79 & 8.45\\
2 & 3 & 0.953 & 0.929 & 0.886 & 8.23 & 6.95 & 6.70 & 6.50 & 0.9972 & 13.48 & 11.65\\
2 & 5 & 0.955 & 0.927 & 0.900 & 10.85 & 9.40 & 9.10 & 9.01 & 0.9966 & 16.77 & 13.90\\
2 & 10 & 0.955 & 0.916 & 0.892 & 17.38 & 15.50 & 14.95 & 15.04 & 0.9974 & 23.90 & 20.40\\
\addlinespace
5 & 0 & 1.000 & 1.000 & 1.000 & 5.52 & 5.35 & 4.20 & 3.50 & 1.0000 & 10.61 & 8.80\\
5 & 1 & 0.933 & 1.000 & 0.997 & 6.89 & 5.85 & 5.45 & 4.76 & 0.9950 & 11.94 & 10.05\\
5 & 3 & 0.936 & 0.951 & 0.921 & 9.48 & 8.15 & 7.90 & 7.24 & 0.9958 & 15.15 & 13.15\\
5 & 5 & 0.939 & 0.938 & 0.894 & 11.93 & 10.65 & 10.15 & 9.66 & 0.9964 & 18.36 & 15.30\\
5 & 10 & 0.946 & 0.915 & 0.891 & 18.15 & 16.60 & 15.85 & 15.56 & 0.9972 & 25.64 & 22.05\\
\addlinespace
10 & 0 & 1.000 & 1.000 & 1.000 & 7.16 & 6.70 & 5.85 & 4.66 & 1.0000 & 13.51 & 11.65\\
10 & 1 & 0.928 & 1.000 & 1.000 & 8.43 & 8.00 & 7.00 & 5.85 & 0.9939 & 15.04 & 13.15\\
10 & 3 & 0.924 & 0.980 & 0.948 & 10.87 & 9.65 & 9.35 & 8.22 & 0.9940 & 17.92 & 15.30\\
10 & 5 & 0.929 & 0.955 & 0.905 & 13.29 & 11.85 & 11.45 & 10.56 & 0.9949 & 20.72 & 17.80\\
10 & 10 & 0.936 & 0.919 & 0.897 & 19.27 & 17.80 & 17.25 & 16.32 & 0.9962 & 27.60 & 24.30\\
\bottomrule
\end{tabular}
\end{table}
\begin{table}[!htb]
\centering\footnotesize
\caption{On/off problem with $t=3$; columns as in Table~\ref{tab:S7}}\label{tab:S73}
\setlength{\tabcolsep}{4pt}
\begin{tabular}{rr ccc cccc ccc}
\toprule
& & \multicolumn{3}{c}{coverage $90\%$} & \multicolumn{4}{c}{median $90\%$ limit} & cov.\ $99\%$ & \multicolumn{2}{c}{median $99\%$}\\
$b$ & $s$ & L & S & A & L & S & A & O & L & L & S\\
\midrule
0.5 & 0 & 1.000 & 1.000 & 1.000 & 2.30 & 2.35 & 0.85 & 1.61 & 1.0000 & 4.61 & 4.65\\
0.5 & 1 & 0.996 & 1.000 & 0.777 & 3.89 & 3.90 & 2.90 & 3.20 & 1.0000 & 6.64 & 6.65\\
0.5 & 3 & 0.949 & 0.923 & 0.861 & 6.73 & 6.70 & 5.80 & 6.00 & 0.9999 & 10.46 & 10.05\\
0.5 & 5 & 0.923 & 0.923 & 0.890 & 9.24 & 9.30 & 8.45 & 8.60 & 0.9955 & 13.42 & 13.15\\
0.5 & 10 & 0.927 & 0.908 & 0.893 & 15.55 & 14.90 & 14.55 & 14.73 & 0.9958 & 20.93 & 20.15\\
\addlinespace
2 & 0 & 1.000 & 1.000 & 1.000 & 3.00 & 2.80 & 2.30 & 2.50 & 1.0000 & 6.10 & 5.90\\
2 & 1 & 0.951 & 1.000 & 0.950 & 4.21 & 4.00 & 3.65 & 3.88 & 0.9996 & 7.86 & 7.30\\
2 & 3 & 0.922 & 0.924 & 0.887 & 7.09 & 6.70 & 6.25 & 6.50 & 0.9956 & 11.17 & 10.50\\
2 & 5 & 0.918 & 0.925 & 0.895 & 9.57 & 9.30 & 8.80 & 9.01 & 0.9935 & 14.24 & 13.30\\
2 & 10 & 0.925 & 0.912 & 0.896 & 15.88 & 15.45 & 14.90 & 15.04 & 0.9951 & 21.36 & 20.15\\
\addlinespace
5 & 0 & 1.000 & 1.000 & 1.000 & 3.95 & 3.90 & 3.50 & 3.50 & 1.0000 & 8.31 & 8.45\\
5 & 1 & 0.934 & 1.000 & 0.997 & 5.32 & 5.35 & 4.70 & 4.76 & 0.9958 & 9.91 & 9.35\\
5 & 3 & 0.920 & 0.941 & 0.902 & 7.92 & 8.00 & 7.20 & 7.24 & 0.9937 & 12.87 & 12.05\\
5 & 5 & 0.914 & 0.933 & 0.898 & 10.42 & 10.55 & 9.65 & 9.66 & 0.9924 & 15.69 & 14.90\\
5 & 10 & 0.920 & 0.913 & 0.893 & 16.50 & 15.90 & 15.55 & 15.56 & 0.9938 & 22.48 & 21.50\\
\addlinespace
10 & 0 & 1.000 & 1.000 & 1.000 & 5.52 & 5.35 & 4.95 & 4.66 & 1.0000 & 10.77 & 10.20\\
10 & 1 & 0.920 & 1.000 & 1.000 & 6.78 & 6.70 & 6.15 & 5.85 & 0.9936 & 12.17 & 11.65\\
10 & 3 & 0.913 & 0.969 & 0.928 & 9.11 & 9.30 & 8.45 & 8.22 & 0.9924 & 14.87 & 14.60\\
10 & 5 & 0.912 & 0.945 & 0.895 & 11.51 & 11.80 & 10.75 & 10.56 & 0.9926 & 17.52 & 17.45\\
10 & 10 & 0.917 & 0.917 & 0.896 & 17.41 & 16.80 & 16.50 & 16.32 & 0.9934 & 24.12 & 22.95\\
\bottomrule
\end{tabular}
\end{table}
\begin{table}[!htb]
\centering\footnotesize
\caption{On/off problem with $t=10$; columns as in Table~\ref{tab:S7}}\label{tab:S710}
\setlength{\tabcolsep}{4pt}
\begin{tabular}{rr ccc cccc ccc}
\toprule
& & \multicolumn{3}{c}{coverage $90\%$} & \multicolumn{4}{c}{median $90\%$ limit} & cov.\ $99\%$ & \multicolumn{2}{c}{median $99\%$}\\
$b$ & $s$ & L & S & A & L & S & A & O & L & L & S\\
\midrule
0.5 & 0 & 1.000 & 1.000 & 1.000 & 2.02 & 2.35 & 0.85 & 1.61 & 1.0000 & 4.32 & 4.65\\
0.5 & 1 & 1.000 & 1.000 & 0.777 & 3.53 & 3.30 & 2.60 & 3.20 & 1.0000 & 6.31 & 6.05\\
0.5 & 3 & 0.963 & 0.929 & 0.864 & 6.30 & 6.10 & 5.55 & 6.00 & 1.0000 & 9.67 & 9.45\\
0.5 & 5 & 0.919 & 0.914 & 0.904 & 8.89 & 8.65 & 8.15 & 8.60 & 0.9959 & 12.73 & 12.50\\
0.5 & 10 & 0.921 & 0.905 & 0.897 & 15.02 & 14.80 & 14.35 & 14.73 & 0.9929 & 19.76 & 19.55\\
\addlinespace
2 & 0 & 1.000 & 1.000 & 1.000 & 3.08 & 2.90 & 2.30 & 2.50 & 1.0000 & 6.17 & 6.35\\
2 & 1 & 0.950 & 1.000 & 0.950 & 4.40 & 4.10 & 3.65 & 3.88 & 1.0000 & 7.78 & 7.65\\
2 & 3 & 0.936 & 0.930 & 0.881 & 6.95 & 6.70 & 6.30 & 6.50 & 0.9947 & 10.82 & 10.65\\
2 & 5 & 0.923 & 0.929 & 0.893 & 9.42 & 9.30 & 8.80 & 9.01 & 0.9941 & 13.70 & 13.50\\
2 & 10 & 0.918 & 0.914 & 0.893 & 15.42 & 15.45 & 14.85 & 15.04 & 0.9931 & 20.72 & 20.15\\
\addlinespace
5 & 0 & 1.000 & 1.000 & 1.000 & 4.01 & 3.90 & 3.35 & 3.50 & 1.0000 & 7.86 & 8.45\\
5 & 1 & 0.935 & 1.000 & 0.998 & 5.23 & 5.35 & 4.65 & 4.76 & 0.9959 & 9.31 & 9.30\\
5 & 3 & 0.925 & 0.949 & 0.897 & 7.66 & 8.00 & 7.10 & 7.24 & 0.9947 & 12.12 & 12.00\\
5 & 5 & 0.920 & 0.932 & 0.892 & 10.05 & 10.20 & 9.50 & 9.66 & 0.9935 & 14.84 & 14.70\\
5 & 10 & 0.914 & 0.915 & 0.894 & 15.99 & 15.85 & 15.40 & 15.56 & 0.9927 & 21.69 & 21.50\\
\addlinespace
10 & 0 & 1.000 & 1.000 & 1.000 & 5.14 & 5.35 & 4.60 & 4.66 & 1.0000 & 9.94 & 10.05\\
10 & 1 & 0.925 & 1.000 & 1.000 & 6.31 & 6.70 & 5.80 & 5.85 & 0.9941 & 11.26 & 11.65\\
10 & 3 & 0.918 & 0.971 & 0.918 & 8.63 & 9.30 & 8.15 & 8.22 & 0.9934 & 13.88 & 14.10\\
10 & 5 & 0.915 & 0.940 & 0.895 & 10.94 & 11.05 & 10.50 & 10.56 & 0.9928 & 16.46 & 16.55\\
10 & 10 & 0.910 & 0.916 & 0.895 & 16.78 & 16.60 & 16.25 & 16.32 & 0.9919 & 23.04 & 22.85\\
\bottomrule
\end{tabular}
\end{table}
Tables~\ref{tab:S7}, \ref{tab:S73} and~\ref{tab:S710} give every setting of the enumeration: $t\in\{1,3,10\}$, $b\in\{0.5,2,5,10\}$ and
$s\in\{0,1,3,5,10\}$.  The supremum over $b$ is over a grid of 161 values including $0$, and its limits are on a
grid of step $0.05$ in $s$, rounded up.

\clearpage
\section{The computed limits: numerical contract and checks}\label{S:num}
\emph{Algorithm.}  For data $(n_i,y_i,z_i)_{i\le N}$ and level $\alpha$, the interval-checked upper limit is computed as follows.
\begin{step}
For each channel and candidate split $\nu_i=0,\dots,n_i$, form the conditional law of $(z_i',y_i')$, two
independent binomials, and the atoms $E_i$ of the channel's term, or the bounds $E_i^-$ of Proposition~\ref{prop:cert} on an interval of $s$.
\end{step}
\begin{step}
Run the recursion over channels $i=N,\dots,1$ on $G$ grid points spanning $\pm R$, $R=\sum_i\max|E_i|$, with
spacing $\delta=2R/(G-2)$.  Every atom is rounded down to a multiple of $\delta$, and none falls outside the grid,
so no probability is discarded.  If every count is zero, all atoms are zero and $R=0$; we then set $R=10^{-6}$,
so that the recursion returns the exact tail probability one and the limit is infinite.  Each step is a linear correlation computed by the fast Fourier transform
with zero padding to a power of two at least $G+4\lceil G/2\rceil+2$, so that nothing wraps around; the maximum
over $\nu_i$ is taken pointwise, $10^{-12}$ is added, the result is clipped to $[0,1]$, and the running minimum from
the left is taken.  The value $g_1(0)$ bounds $\pl_x$; the tail event includes equality, $c\le0$.
\end{step}
\begin{step}
Bisect on $[0,5000]$ for 30 halvings, or on $[5000,10^6]$ for 40 when $\pl_x(5000)>\alpha$, for the starting value
$a_0$; report $\infty$ if $\pl_x(10^6)>\alpha$.
\end{step}
\begin{step}
Set $\sbar\leftarrow a_0$, $a\leftarrow a_0$, $h\leftarrow h_0=0.05$, $h_{\max}=\max(8,a_0/100)$ and $a_c\leftarrow2a_0+20$, and repeat the
following.  If $a<a_c$, let $b=\min(a+h,a_c)$ and bound $\pl_x$ on $[a,b]$: if the bound is at most $\alpha$, set $a\leftarrow b$ and
$h\leftarrow\min(2h,h_{\max})$; otherwise, if $h>h_0$, set $h\leftarrow\max(h_0,h/2)$; otherwise set $\sbar\leftarrow b$ and $a\leftarrow b$.  If
$a\ge a_c$, bound $\pl_x$ on $[a,\infty)$: if the bound is at most $\alpha$, stop; otherwise report $\infty$ if $a_c>10^6$, and set
$a_c\leftarrow2a_c$ if not.
\end{step}
In exact arithmetic step 4 keeps the invariant that every $s$ in $[a_0,a)$ lies in an interval whose bound is at
most $\alpha$ or in an interval $[b-h_0,b]$ with $b\le\sbar$, and when it stops $[a,\infty)$ is covered by an accepted bound.
Since $\sbar\ge a_0$ throughout, $\pl_x(s)\le\alpha$ for every $s>\sbar$.  The search terminates: between two advances of $a$,
each by at least $h_0$ unless $a$ reaches $a_c$, there are at most $\lceil\log_2(h_{\max}/h_0)\rceil$ halvings, $a$ reaches $a_c$ after
finitely many advances, and $a_c$ doubles at most until it exceeds $10^6$.  An infinite report means only that no
finite limit was interval-checked.

\emph{Floating point.}  On the first 20 data sets of task~2 at $s=5$, $10$ and $20$, with $G=2^{12}$, the recursion
computed as above exceeded the same recursion computed by direct convolution in IEEE quadruple precision,
with binomial probabilities also in quadruple precision, by $4.8\times10^{-12}$ to $1.0\times10^{-11}$ in all 60 cases,
which is the accumulated guard; no atom position $E/\delta$ lay within $10^{-9}$ of an integer other than zero, where
rounding in double precision could move an atom up one cell.  These checks support but do not prove a
floating-point bound.

\emph{Bisection and interval-checked limits.}  On the 300 data sets per signal level of Table~\ref{tab:ten}, both
truths and both levels, the interval-checked limit was never below the bisection limit.  It exceeded it in $31$ to
$69\%$ of data sets, by at most $0.05$ at $90\%$ and $0.2$ at $99\%$, and by a median of $0.15$ to $1.3\%$ of the limit where
it did; the excess is the minimum step $h_0$, not a missed part of the region.  On the same data sets, for
$s>0$, coverage of the interval-checked interval $[0,\sbar]$ and of the plausibility region at the true $s$ differed in at
most one data set per row.

\emph{Grid.}  With the challenge constants repeated, $b_i=0.3$, $\varepsilon_i=0.1$ and $s=5$, 40 data sets each, refining the
grid from $G_0$ to $4G_0$ and $16G_0$ lowered the median $90\%$ limit from $10.02$ to $9.98$ and $9.97$ for $N=10$,
$G_0=2^{15}$, and from $7.15$ to $7.07$ and $7.05$ for $N=50$, $G_0=2^{16}$.  The median decreases at $16G_0$ were $0.05$ and $0.09$, the
differences of the rounded medians being $0.05$ and $0.10$, and the largest decreases were $0.07$ and $0.11$.

\emph{Recursion against the exact maximum.}  On 200 random data sets with two or three channels, counts
$n_i\le3$, $y_i\le5$, $z_i\le7$, $s\in\{0.5,2,5\}$ and the weights of the paper, the recursion was never below the maximum
enumerated over all latent vectors.  With $t_i\in\{1,3.3,15\}$ and $u_i\in\{5,10,50\}$ its excess in $\pl$ had median $0.004$,
$90\%$ quantile $0.025$ and maximum $0.079$ in the index order, and median $0.0005$, $0.021$ and $0.059$ for the
better of the index and reversed orders.  With $t_i=1$ and $u_i=100$ the figures were $0.006$, $0.039$ and $0.125$, and
$0.002$, $0.029$ and $0.081$.  For the two-channel example $x_1=(1,1,1)$, $x_2=(2,0,1)$, $t=(3.3,1)$, $u=(10,5)$ at $s=1$
the exact maximum is $0.9644$, and the recursion gives $0.9687$ in the index order and $0.9750$ in the reversed
order.

A schematic example shows where the excess comes from.  Unit~1 has one candidate, with $\pr(E_1=-1)=\pr(E_1=1)=0.4$
and $\pr(E_1=0)=0.2$.  Unit~2 has two candidates with mean zero,
\begin{center}\small
\begin{tabular}{l ccccc}
value of $E_2$ & $-2$ & $-1$ & $0$ & $1$ & $2$\\

candidate A & 0 & 0.6 & 0.1 & 0 & 0.3\\
candidate B & 0.3 & 0 & 0.1 & 0.6 & 0\\
\end{tabular}
\end{center}
whose tail probabilities cross.  The recursion chooses B when $E_1=-1$, since $g_2(-1)=\pr_B(E_2\le1)=1$, and A when
$E_1=0$ or $1$, since $g_2(0)=\pr_A(E_2\le0)=0.7$ and $g_2(1)=\pr_A(E_2\le-1)=0.6$, so that
$g_1(0)=0.4\times1+0.2\times0.7+0.4\times0.6=0.78$.  Fixing A gives $0.66$ and fixing B gives $0.60$, so the exact maximum is $0.66$.
In the reversed order the recursion gives $0.66$, because the remaining unit has no choice of candidate.

\end{document}